\documentclass[11pt]{article}

\usepackage[a4paper,margin=27mm]{geometry}

\usepackage[T1]{fontenc}
\usepackage{lmodern,amsmath,amssymb,amsthm,mathtools,microtype}
\usepackage{array,booktabs,tabularx,tikz}

\usepackage{hyperref}
\usepackage{enumitem}

\setlist{topsep=4pt,itemsep=2pt}

\newtheorem{theorem}{Theorem}[section]
\newtheorem{lemma}[theorem]{Lemma}
\newtheorem{proposition}[theorem]{Proposition}
\newtheorem{corollary}[theorem]{Corollary}
\theoremstyle{definition}
\newtheorem{definition}[theorem]{Definition}
\theoremstyle{remark}
\newtheorem{remark}[theorem]{Remark}

\newcommand{\T}{\mathbb T}
\newcommand{\R}{\mathbb R}

\newcommand{\N}{\mathbb N}

\newcommand{\FP}{\mathrm{FP}}

\newcommand{\PSPACE}{\mathrm{PSPACE}}

\title{Feasible computation for the one-dimensional\\ 
nonlinear Klein--Gordon equation}
\author{Nikolay Bazhenov, Manat Mustafa, Achenef Tesfahun}

\date{\today}

\begin{document}
\maketitle
\begin{abstract}
We study the bit complexity of the real periodic defocusing cubic
Klein--Gordon equation in one space dimension. We prove that
$\FP=\#\mathrm P$ if and only if, for every fixed pair of smooth
polynomial-time computable initial functions, the spatial profile
$x\mapsto u(1/4,x)$ is polynomial-time computable.
For the upper bound we treat semilinear transport systems with
constant rational velocities and polynomial reactions with rational
coefficients. On a fixed finite time interval, each component of a bounded
classical solution with polynomial-time computable Lipschitz initial
data can be evaluated in polynomial time using two nonadaptive
queries to a single $\#\mathrm P$ function.
For the converse we encode an indefinite integral in one smooth
initial velocity and control the nonlinear correction by finite
propagation. For initial data of fixed Gevrey order supplied by
point-evaluation oracles with quantitative bounds, we also give a
Fourier--Galerkin algorithm in $H^1\times L^2$. Its bit complexity
outside the oracles is polynomial in the requested precision, the
time horizon, the norm bound, the reciprocal Fourier-weight
parameter, and the encoding lengths of the rational inputs.
\end{abstract}



\section{Introduction and preliminaries}
\label{sec:conventions}
In recent years, considerable progress has been made in the study
of the computational complexity of partial differential equations
(PDEs). We refer to, e.g., the works \cite{SSTZ2021} on linear PDE
systems with analytic data, \cite{SS2021} on symmetric hyperbolic
systems with algebraic data, \cite{KPSZ2023} on linear evolutionary
PDEs, and \cite{BBK2023} on Laplace and diffusion equations. (For a more detailed discussion of related work, we refer to
Subsection~\ref{subsect:related-work}).
In particular, some novel connections between the complexity of
evaluating solutions of PDEs and that of classical counting problems 
were discovered.
An important question in this area is to what extent the results obtained for
linear equations can be extended to nonlinear ones.

In this work we study the bit complexity of the real periodic Cauchy problem
\begin{equation}\label{eq:main-kg}
 u_{tt}-u_{xx}+u+u^3=0,\qquad
 u(0,x)=f(x),\quad u_t(0,x)=g(x),\qquad
 x\in\T=\R/(2\pi\mathbb Z).
\end{equation}
The requested error is $2^{-n}$, and computational cost is measured in
bit operations. For fixed polynomial-time computable initial functions,
we ask how difficult it is to evaluate the solution at a variable
observation point. This is the fixed-data question of Koswara, Pogudin,
Selivanova, and Ziegler \cite[Question~2]{KPSZ2023}, considered here for
a nonlinear equation.

Our main result is a counting upper bound for a class
of polynomial semilinear transport systems
\[
 \partial_t z_i+c_i\partial_xz_i=F_i(z),
 \qquad z_i(0,x)=z_i^0(x).
\]
The velocities and polynomial coefficients are rational and fixed.
Theorem~\ref{thm:transport-counting} shows that, for fixed periodic
Lipschitz initial functions computable in polynomial time, a bounded
classical solution with continuous first derivatives on a fixed cylinder
$[0,T]\times\T$ is pointwise computable in $\FP^{\#\mathrm P}$.
More precisely, each component can be evaluated in deterministic
polynomial time with two nonadaptive queries to one fixed counting
function. Only the observation point and the requested precision vary.
For fixed polynomial-time computable $f\in C^2(\T)$ and $g\in C^1(\T)$,
the first-order formulation of \eqref{eq:main-kg} yields
$u,u_t,u_x\in\FP^{\#\mathrm P}$ on $[0,T]\times\T$ for every fixed
rational $T>0$ (Corollary~\ref{cor:kg-counting}).

For the lower bound, Theorem~\ref{thm:fixed-data-hardness} constructs
one fixed smooth polynomial-time computable initial velocity $g$,
with $f=0$, such that polynomial-time computation of
$x\mapsto u(1/4,x)$ implies $\FP=\#\mathrm P$. Thus
$\FP=\#\mathrm P$ holds if and only if, for every fixed pair of
smooth polynomial-time computable initial functions, the spatial
profile at time $1/4$ is polynomial-time computable
(Corollary~\ref{cor:collapse}).

A complementary result concerns data supplied uniformly with
quantitative regularity bounds. For each fixed Gevrey order,
Theorem~\ref{thm:kg-gevrey-ptime} gives an algorithm that computes a trigonometric polynomial
pair approximating $(u(t),u_t(t))$ in $H^1\times L^2$.
The algorithm runs in time polynomial in $n$ and in the numerical values of the time
and Gevrey parameters, with the input lengths also counted. The
algorithm receives point-evaluation oracles (see Subsection~\ref{subsect:data} for details) and a bound on the weighted
Fourier norm of the initial data. Thus it gives a uniform tractability
result under stronger information about the input than is assumed in
the fixed smooth-data problem. Table~\ref{tab:main-results} summarizes
the conclusions for Eq.~\eqref{eq:main-kg}.

\begin{table}[htbp]
\centering\small
\renewcommand{\arraystretch}{1.22}
\begin{tabularx}{\linewidth}{@{}>{\raggedright\arraybackslash}p{.28\linewidth} >{\raggedright\arraybackslash}p{.265\linewidth} >{\raggedright\arraybackslash}X@{}}
\toprule
Initial data & Output to error $2^{-n}$ & Complexity \\
\midrule
Fixed polynomial-time computable $f\in C^2(\T)$, $g\in C^1(\T)$
& $u$, $u_t$, $u_x$ at $(t,x)$
& $\FP^{\#\mathrm P}$ on each fixed finite horizon
(Corollary~\ref{cor:kg-counting}) \\
One smooth polynomial-time $g$, with $f=0$
& $u(1/4,x)$ with $x$ variable
& Polynomial-time evaluation implies \mbox{$\FP=\#\mathrm P$}
(Theorem~\ref{thm:fixed-data-hardness}) \\
Gevrey data with supplied bounds, fixed order $q$
& $(u,u_t)$ in $H^1\!\times L^2$ at time $t\leq T$
& Polynomial in $n,T,A,\sigma_0^{-1}$ and the rational input lengths
(Theorem~\ref{thm:kg-gevrey-ptime}) \\
\bottomrule
\end{tabularx}
\caption{Bit complexity for the periodic cubic Klein--Gordon equation.
The Gevrey bound counts bit operations and oracle queries. The bound
excludes the time spent answering data queries.}
\label{tab:main-results}
\end{table}

We expand the characteristic integral equations and represent the
terms by ordered trees. For a fixed time horizon, truncating by the
number of reaction vertices keeps the tree size polynomial in $n$
(Lemma~\ref{lem:tree-codes-v2}). We can evaluate each integrand at
rational arguments in polynomial time (Lemma~\ref{lem:integrands-v2})
and approximate the sum of integrals using two nonadaptive queries
to a single $\#\mathrm P$ function
(Lemma~\ref{lem:counting-quadrature-v2}).

For the lower bound, we encode a hard indefinite integral in the
free-wave term by placing rescaled copies of a fixed integrand
in the initial velocity. A finite propagation argument
(Lemma~\ref{lem:strip-recovery}) allows us to control the
contribution of the mass and cubic terms and recover the integral
from the spatial profile $u(1/4,\cdot)$
(Theorem~\ref{thm:fixed-data-hardness}).

For Gevrey data, we derive a quantitative Fourier decay estimate
that determines the Galerkin cutoff
(Subsections~\ref{subsect:2.1} and~\ref{subsect:2.2}).
We then establish polynomial bounds on the bit complexity of
computing the initial Fourier coefficients from point values
(Lemma~\ref{lem:fourier-access}) and solving the resulting
finite-dimensional system by a rational Taylor method
(Proposition~\ref{prop:galerkin-bit-algorithm}).

\subsection{Real complexity background}

We use the bit model of real computation from \cite{Ko1991}; see
\cite{PourElRichards1989,Weihrauch2000} for the general background on computable analysis.
The requested accuracy is $2^{-n}$, where $n$ is supplied in unary. We denote by $1^n$ the unary representation of $n$, i.e., the string consisting of $n$ consecutive ones.
Other integers are represented in binary unless stated otherwise.
A rational number is given by its signed numerator and positive
denominator, and the lengths of both are counted. An explicit dyadic
number $p2^{-r}$ is represented by the binary integer $p$ and the
unary nonnegative denominator exponent $r$; its encoding length is
$O(\operatorname{bits}(p)+r+1)$. When the exponent is fixed by an
accuracy request, an oracle returns only the numerator. Leading zeroes
in binary integers are omitted. The estimates below hold with
the usual quadratic-time algorithms for integer arithmetic.

Recall that a function $C\colon\{0,1\}^*\to\N$ belongs to
$\#\mathrm P$ if some nondeterministic polynomial-time Turing
machine has exactly $C(w)$ accepting computation paths on each
input $w$ \cite[Definitions~2.1--2.2]{Valiant1979Permanent}.

\begin{definition}\label{def:real-model}
A \emph{Cauchy name} of $x\in\R^d$ returns, on input $1^m$, an
integer vector $a_m\in\mathbb Z^d$ such that for $ x_m=2^{-m}a_m$,
\[
	\|x-x_m\|_\infty\leq2^{-m}.
\]
Thus every coordinate of $x_m$ is an integer multiple of $2^{-m}$;
the fractions need not be in lowest terms.

Let $K\subseteq\R^d$ be a fixed compact box, that is, a Cartesian
product of closed bounded intervals, and let $F:K\to\R^k$ be fixed.
We call $F$ \emph{polynomial-time computable} if one oracle
Turing machine, given $1^n$ and any Cauchy name of any $x\in K$,
outputs a dyadic vector $b$ with
$\|F(x)-b\|_\infty\leq2^{-n}$ in time bounded by a fixed polynomial
in $n$. This bound is uniform in $x$ and in the choice of its name.
Writing oracle queries and reading answers and outputs are included
in the running time. When rational arguments are supplied directly,
their total binary encoding length is also counted.

We write $F\in\FP^{\#\mathrm P}$ if the same computation can be
performed with additional oracle access to one fixed counting function
$C\in\#\mathrm P$. A query is a finite binary word $w$, and the
answer is the exact integer $C(w)$ in binary. The machine pays for
writing the query, reading the answer, and all arithmetic that produces
the dyadic output, but not for the counting oracle's internal work.
This is the notion called ``computable in $\#\mathrm P$'' in
\cite[Definition~13]{KPSZ2023}.
\end{definition}

The notation $\FP=\#\mathrm P$ means that every $\#\mathrm P$
counting function has a deterministic polynomial-time algorithm.
Although a count is nonnegative, the deterministic machine may
subtract two counts and multiply by a dyadic factor. Such operations
are part of the real-function oracle convention; they do not assume
closure of the discrete class $\#\mathrm P$ under subtraction.
A count can be computed in polynomial space by enumerating
polynomial-length witnesses and maintaining a polynomial-bit counter.
Every $\FP^{\#\mathrm P}$ bound below therefore gives polynomial-space
computability for the same fixed-data problem, with input, working,
and output space all counted.

For the standard dyadic-evaluation criterion on $[0,1]$,
see \cite[Proposition~2.2]{KoYu2007}. We prove the direction
needed here for fixed finite-dimensional rational boxes,
allowing an auxiliary counting oracle.

\begin{lemma}\label{lem:dyadic-modulus}
Let $K=\prod_{i=1}^d[a_i,b_i]$, where $a_i,b_i\in\mathbb Q$ and $a_i<b_i$,
be fixed. Suppose that $F:K\to\R^{d'}$ has a modulus $\mu\colon \N \to \N$ such that
\[
 \|x-y\|_\infty\leq2^{-\mu(n)}
 \quad\Longrightarrow\quad
 \|F(x)-F(y)\|_\infty\leq2^{-n}.
\]
Suppose also that $\mu$ is polynomially bounded and polynomial-time
computable. Assume that a single algorithm, given any dyadic vector
$\alpha\in K$ and $1^n$, approximates $F(\alpha)$ to within $2^{-n}$
in time polynomial in $n$ and the encoding length of $\alpha$.
Then $F$ is polynomial-time computable from Cauchy names. If the
dyadic evaluation algorithm uses a fixed $\#\mathrm P$ oracle, then
$F\in\mathrm{FP}^{\#\mathrm P}$.
For a fixed Lipschitz constant $L$, one may use
$\mu(n)=n+\lceil\log_2(1+L)\rceil$.
\end{lemma}
\begin{proof}
Choose a fixed integer $m_0$ with $2^{-m_0}\leq\min_i(b_i-a_i)$ and put
$m=\max\{\mu(n+1),m_0\}$. Then each coordinate interval contains a point
of $2^{-m}\mathbb Z$. Given a Cauchy name of $x\in K$, query it on input $1^m$ to obtain a dyadic approximation $x_m\in(2^{-m}\mathbb Z)^d$ satisfying \(\|x-x_m\|_\infty\leq 2^{-m}\), as in Definition~\ref{def:real-model}. 
For each coordinate put
\[
 \ell_i=2^{-m}\lceil2^m a_i\rceil,\qquad
 r_i=2^{-m}\lfloor2^m b_i\rfloor,\qquad
 y_i=\min\{r_i,\max\{\ell_i,(x_m)_i\}\}.
\]
Then $y\in K\cap(2^{-m}\mathbb Z)^d$. Clipping either moves
$(x_m)_i$ towards $x_i$, or leaves $y_i$ and $x_i$ in the same
boundary cell of width at most $2^{-m}$. Hence
$\|y-x\|_\infty\leq2^{-m}$. The endpoints are fixed rationals,
so computing this clipping uses polynomially many bits and operations
in $m$. The modulus and dyadic evaluation at $y$ each contribute at most
$2^{-n-1}$, for a total error of at most $2^{-n}$. For the spatial
variable on $\T$, apply the argument to the periodic lift on a larger
rational interval. For a Lipschitz constant $L$, the stated modulus $\mu(n)$ follows from
$L2^{-\mu(n)}\leq2^{-n}$.
\end{proof}

A function on $\T$ is evaluated through its $2\pi$-periodic
representative on $\R$. Only fixed bounded intervals are used:
$[-1,8]$ for Fourier quadrature, and a sufficiently large interval
containing the characteristic displacements when the time horizon is
fixed. The initial-data oracles are assumed to evaluate these periodic
representatives on the required intervals. Equivalently, one can use
finitely many overlapping coordinate intervals on the circle; their
transition maps are translations by fixed multiples of the
polynomial-time computable real $2\pi$. Approximating these translations
is sufficient because the functions have a known or fixed modulus of
continuity. No exact test at a multiple of $2\pi$ is required.

\subsection{Uniform data access versus fixed data}\label{subsect:data}

\begin{definition}\label{def:enriched-access}
Write $\mathbb D=\mathbb Z[1/2]$ for the dyadic rationals, and fix a
bounded interval $I\subseteq\R$. A \emph{point-evaluation oracle} for
$h:I\to\R$ is a function
\[
 \mathcal O_h:(I\cap\mathbb D)\times\N\longrightarrow\mathbb Z
 \quad\text{such that}\quad
 |h(a)-2^{-m}\mathcal O_h(a,m)|\leq2^{-m}
\]
for every dyadic $a\in I$ and every $m\in\N$. The precision request
is encoded as $1^m$. If $a=p2^{-r}$, its input denominator exponent
$r$ is independent of the requested output accuracy $m$.

For the Gevrey algorithm the data are supplied as
$(\mathcal O_f,\mathcal O_g,A,\sigma_0)$, where the oracles evaluate
the continuous real $2\pi$-periodic representatives $f,g$ on
$I=[-1,8]$, $A\in\mathbb Q_{>0}$, and
$\sigma_0\in\mathbb Q\cap(0,1]$. For the fixed integer $q\geq1$,
the supplied parameters are assumed to satisfy
\[
 \sum_{k\in\mathbb Z}e^{2\sigma_0|k|^{1/q}}
 \bigl((1+k^2)|\widehat f(k)|^2+|\widehat g(k)|^2\bigr)\leq A^2,
 \qquad
 \widehat h(k)=\frac1{2\pi}\int_0^{2\pi}h(x)e^{-ikx}\,dx.
\]
This is the bound \eqref{eq:kg-input-gevrey} in the norm notation of
Section~\ref{sec:kg-gevrey}. The Fourier series converge absolutely;
continuity identifies their sums with the functions evaluated by the
oracles. Thus the promise concerns these particular representatives,
not arbitrary modifications on a set of measure zero. Its validity
is an input hypothesis, not something the algorithm must decide.

The output consists of an integer $N$ and two finite arrays
$(c_k)_{|k|\leq N}$ and $(d_k)_{|k|\leq N}$ in $\mathbb D+i\mathbb D$,
with $c_{-k}=\overline{c_k}$ and $d_{-k}=\overline{d_k}$. They represent
the real trigonometric polynomials
\[
 p_n^u(x)=\sum_{|k|\leq N}c_ke^{ikx},\qquad
 p_n^v(x)=\sum_{|k|\leq N}d_ke^{ikx}.
\]
The required error in $H^1\times L^2$ is stated in
Theorem~\ref{thm:kg-gevrey-ptime}.
\end{definition}

The uniform algorithm counts bit operations and the number, encoding
lengths, and requested precisions of its oracle calls. Its bound
excludes the internal work of $\mathcal O_f$ and $\mathcal O_g$.
If each oracle answers queries in time polynomial in the encoding
length of the dyadic argument and the requested precision, the total
running time is polynomial in $\Gamma_{\mathrm{in}}$ as defined below.
This polynomial may depend on the two oracle time bounds. A common
polynomial bound for a family of oracles gives a uniform total
time bound for that family.

For this algorithm put
\[
 \Gamma_{\mathrm{in}}=n+1+T+A+\sigma_0^{-1}+\ell,
\]
where $\ell$ is the total binary encoding length of the rational
numerical inputs. A polynomial bound in $\Gamma_{\mathrm{in}}$ allows dependence on the
numerical values of $T,A,\sigma_0^{-1}$, as well as on their
encoding lengths. 
In particular it need not be polynomial in the
binary length of a large time horizon. The order $q$ is fixed
throughout. For a real query time, an algorithm reads only a finite
part of its Cauchy name, at a precision bounded in the proof.

The counting results use the fixed-data formulation of
\cite[Question~2]{KPSZ2023}. The equation, initial functions, finite
time interval, and relevant solution bounds are fixed before the
algorithm is chosen. Only the observation point and the requested
accuracy vary. Bounds on the solution or on a fixed derivative may
therefore occur as constants in the algorithm. The results do not
give a procedure for extracting such bounds from arbitrary programs
for smooth functions. Likewise, an assertion about every fixed
derivative permits the algorithm to depend on its order.

Table~\ref{tab:parameters} distinguishes the discretization and precision
parameters used in the three proofs.

\begin{table}[htbp]
\centering\small
\begin{tabularx}{\linewidth}{@{}>{\raggedright\arraybackslash}p{.22\linewidth}
>{\raggedright\arraybackslash}p{.23\linewidth}>{\raggedright\arraybackslash}X@{}}
\toprule
Argument & Symbols & Meaning \\
\midrule
All three bounds & $n$, $T$ & Requested error $2^{-n}$ and end of the time interval. \\
Gevrey evolution & $q,\sigma_0,A,B,\Gamma_{\mathrm{in}}$ & Order, initial Fourier-weight parameter, norm bounds, and parameter in the running-time bound. \\
Fourier approximation & $N,J_{\rm F}$ & Galerkin cutoff and number of Fourier sample points. \\
Taylor evolution & $J_0,m,P,r$ & Number of time steps, Taylor degree, working bits, and target bits per coordinate. \\
Transport expansion & $B,M_{\rm tr},A_F$ & Solution bound in the maximum norm, radius of a complex maximum-norm ball, and bound on the polynomial right-hand side. \\
Characteristic expansion & $J,k_{\max},K$ & Number of time intervals,
truncation order on each interval, and an upper bound on the number
of vertices after substitution. \\
Integral recovery & $H, A_j, n_u$ & Indefinite integral, rescaling factor, and precision requested of the solution algorithm. \\
\bottomrule
\end{tabularx}
\caption{Parameters used in Sections~\ref{sec:kg-gevrey}--\ref{sec:fixed-data-hardness}.}
\label{tab:parameters}
\end{table}

\subsection{Related work}\label{subsect:related-work}

Our fixed-data formulation follows Koswara, Pogudin, Selivanova,
and Ziegler \cite[Question~2]{KPSZ2023}. Under their regularity
and difference-scheme hypotheses, they obtain a counting upper
bound for linear evolutionary systems, including the periodic wave
equation \cite[Theorem~4(c) and Example~31(b)]{KPSZ2023}.
Their Theorem~4(b) also gives a linear transport equation with
variable velocity for which polynomial-time evaluation would imply
$\mathrm P=\PSPACE$. Here the velocities are constant and the
nonlinearity enters through a polynomial reaction.

General integral-equation results give a useful comparison. Ko
\cite{Ko1992} proved polynomial-space computability for nonlinear
Volterra integral equations of the second kind with polynomial-time
computable data and a kernel that is Lipschitz in the solution
variable. This class already admits polynomial-space complete
solutions, since Kawamura's polynomial-time Lipschitz ODE example
can be written as such an integral equation \cite{Kawamura2010}.
Kawamura, Ota, R\"osnick, and Ziegler subsequently obtained
$\PSPACE$-hardness with a $C^1$ right-hand side and counting-hierarchy
hardness for each prescribed finite smoothness order $k\geq2$
\cite{KORZ2014}.
Theorem~\ref{thm:transport-counting} uses the specific structure of
constant transport velocities and a fixed polynomial dependence on
the state. Its proof supplies finite products with polynomial-length
descriptions and polynomial-time evaluation, leading to a counting
upper bound for this class.

Tree representations of nonlinear wave equations are established in
the literature. Bakhtin and Mueller \cite{BakhtinMueller2010} construct
stochastic cascades for the one-dimensional wave equation with an
analytic nonlinearity. Henry-Labord\`ere and Touzi
\cite{HenryLabordereTouzi2021} obtain branching representations for
nonlinear Cauchy problems and develop Monte Carlo approximations,
including examples of nonlinear Klein--Gordon equations.
Chan and Privault \cite[\S7.1]{ChanPrivault2026} use stochastic
branching to approximate solutions of the defocusing cubic
Klein--Gordon equation in two space dimensions. For the counting
bound in Section~\ref{sec:transport-v2}, the key issue is to control
the lengths of the tree descriptions and the precision needed to
evaluate each integrand after repeated substitution.

Panizzi \cite{Panizzi2012} and Guo and Titi
\cite[Propositions~4.1 and~4.2]{GuoTiti2013} give lower bounds on
the spatial analyticity radius for periodic Klein--Gordon equations.
Kawamura, M\"uller, R\"osnick, and Ziegler \cite{KMRZ2015} study the
bit complexity of numerical operators on analytic and Gevrey
functions with supplied regularity parameters.

For polynomial ODEs, Bournez, Gra\c{c}a, and Pouly \cite{BGP2012}
give bounds in terms of the precision, elapsed time, and a bound on
the solution. Pouly and Gra\c{c}a \cite{PoulyGraca2016} give complexity
bounds in terms of the pseudo-length of the solution curve
(Definition~12 therein). Their algorithm does not require
this quantity as input and has exponential dependence on
the dimension. In our Fourier--Galerkin systems the
dimension grows with the requested precision, while the degree is
fixed and the monomials can be listed explicitly.
Proposition~\ref{prop:galerkin-bit-algorithm} and
Corollary~\ref{cor:fixed-degree-taylor} track the operation count
and the lengths of intermediate integers as the dimension grows.

Related effective PDE results use other equation classes or input
representations. Selivanova, Steinberg, Thies, and Ziegler \cite{SSTZ2021} give bit-cost
bounds for linear PDE systems with analytic data. For symmetric
hyperbolic systems with algebraic data, Selivanova and Selivanov
\cite{SS2021} combine symbolic arithmetic and a finite-difference
scheme to obtain bit-cost bounds for a prescribed accuracy.
Even qualitative wave computability depends on the representation:
Pour-El and Richards constructed computable initial data for the
three-dimensional wave equation whose solution at a later time is
noncomputable \cite{PourElRichards1981}, whereas Weihrauch and Zhong
proved computability of wave propagation in suitable differentiable
and Sobolev representations \cite{WeihrauchZhong2002}.
For the inhomogeneous linear Klein--Gordon equation on $\R$,
Lu and Jiang \cite[Theorem~3.1]{LuJiang2008} study computability
of the solution operator in Sobolev spaces.
Bacho, Selivanova, and Ziegler show a corresponding distinction at
the level of polynomial time for $L^2$ data. Unless
$\#\mathrm P_1\subseteq\mathrm{FP}_1$ (unary inputs), polynomial-time
Fourier access can coexist with a hard sequence of individual cell
averages, and polynomial-time step approximation in mean can coexist
with a hard zeroth Fourier coefficient
\cite[\S2.6, Theorems~20--21]{BSZ2026}. Our uniform input supplies
both point values and a quantitative Fourier decay bound, as specified
in Definition~\ref{def:enriched-access}.

The lower bound uses the established counting complexity of
integration \cite{Ko1991}. Bacho, Boche, and Kutyniok prove
$\#\mathrm P_1$- and $\#\mathrm P$-completeness results for specified
Laplace and diffusion problems \cite{BBK2023}. For scalar
constant-coefficient equations $P_y(D)y=P_v(D)v$ with polynomial-time
coefficients and initial values, Fono, Wedlich, Boche, and Kutyniok relate the complexity
of the response to polynomial divisibility. When $P_y$ does not divide
$P_v$, a smooth polynomial-time input can have a $\#\mathrm P$-complete
response \cite[Theorem~15 and Proposition~20]{FWBK2026}.
For the one-dimensional periodic wave equation, Bacho, Selivanova,
and Ziegler \cite[Theorem~37(2)]{BSZ2026} construct smooth
polynomial-time computable data for which polynomial-time
computation of a single solution value would imply
$\#\mathrm P_1\subseteq\mathrm{FP}_1$.
In Theorem~\ref{thm:fixed-data-hardness} we fix the observation time
and vary the spatial coordinate. This coordinate encodes the upper
endpoint of an indefinite integral, so polynomial-time evaluation
of the profile would imply $\FP=\#\mathrm P$. Lemma~\ref{lem:strip-recovery} controls the
contribution of $u+u^3$ to the recovery error.

The paper is arranged as follows.
Sections~\ref{sec:kg-gevrey} and \ref{sec:transport-v2} prove the
Gevrey and counting upper bounds, respectively.
Section~\ref{sec:fixed-data-hardness} gives the fixed-time lower bound.
Section~\ref{sec:extensions} combines the results and treats odd
polynomial reactions and a local Dirac--Klein--Gordon system.
Appendix~\ref{app:precision} records the rounding and integer-length
estimates for the Gevrey algorithm.

\section{A parameterized polynomial-time theorem for Gevrey data}
\label{sec:kg-gevrey}

We use normalized Lebesgue measure on $\T=\R/(2\pi\mathbb Z)$.
Thus the Fourier coefficients are
\[
\widehat h(k)=(2\pi)^{-1}\int_0^{2\pi}h(x)e^{-ikx}\,dx.
\]
Fix an integer $q\geq1$, put $a=1/q$, and let
\[
 W_\sigma=e^{\sigma |D|^a},\qquad
 \|(f,g)\|_{\sigma,q}^2
 =\|W_\sigma f\|_{H^1}^2+\|W_\sigma g\|_{L^2}^2.
\]
The operator $W_\sigma$ multiplies the $k$th Fourier coefficient by
$e^{\sigma|k|^a}$, so the weighted norm gives a quantitative Fourier
decay bound. The case $q=1$ gives spatial analyticity; larger $q$ give
Gevrey regularity. The integer $q$ is fixed, not supplied as input.
We consider the real equation
\begin{equation}\label{eq:kg-cubic-ptime}
 u_{tt}-u_{xx}+u+u^3=0,\qquad (u,u_t)|_{t=0}=(f,g).
\end{equation}
The positive sign of the cubic term makes the equation defocusing:
its conserved energy contains the nonnegative potential
$\|u\|_4^4/4$. We measure the output in the energy space
$\mathcal H=H^1(\T)\times L^2(\T)$, equipped with
$\|(f,g)\|_{\mathcal H}^2=\|f\|_{H^1}^2+\|g\|_{L^2}^2$.
The normalized Sobolev norm is
$\|f\|_{H^1}^2=\sum_{k\in\mathbb Z}(1+k^2)|\widehat f(k)|^2$.

\begin{theorem}
\label{thm:kg-gevrey-ptime}
Fix an integer $q\geq1$. Suppose that the continuous periodic
representatives of the real initial data $f,g$ are supplied by
point-evaluation oracles as in Definition~\ref{def:enriched-access},
together with positive rational bounds $A$ and $0<\sigma _0\leq1$
satisfying
\begin{equation}\label{eq:kg-input-gevrey}
 \|(f,g)\|_{\sigma _0,q}\leq A.
\end{equation}
Given a rational horizon $T\geq0$, a rational query time $t\in[0,T]$,
and $n\in\N$, one can compute real trigonometric polynomials $p_n^u,p_n^v$
such that the unique mild solution of Eq.~\eqref{eq:kg-cubic-ptime}, with
$(u,u_t)\in C([0,T];\mathcal H)$, satisfies
\[
 \|(u(t),u_t(t))-(p_n^u,p_n^v)\|_{\mathcal H}\leq2^{-n}.
\]
The number of bit operations outside the data oracles, the number of
oracle calls, and the lengths and requested precisions of all calls are
bounded by a polynomial, depending only on $q$, in
\begin{equation}\label{eq:kg-complexity-parameters}
 n+1+T+A+\sigma _0^{-1}+\ell,
\end{equation}
where $\ell$ is the total binary encoding length of the rational numerical
inputs. If the data oracles take polynomial time in argument length and
requested precision, composition gives a polynomial bound for the
entire computation.

The conclusion also holds for a Cauchy-name query time, with an explicit
modulus of continuity and a polynomial input-precision bound. In particular,
for every fixed pair of polynomial-time computable data satisfying
Eq.~\eqref{eq:kg-input-gevrey}, and every fixed $T$, the map
$t\mapsto(u(t),u_t(t))$ is polynomial-time computable on $[0,T]$ in the
energy norm. The solution is smooth; uniqueness is asserted in the
larger class of mild energy solutions defined below.
\end{theorem}

The above bound depends polynomially on the numerical values of $T,A,\sigma_0^{-1}$. Consequently, it does not imply polynomial-time computability with respect to $n$ and the binary encoding lengths of the rational inputs alone. 
A Gevrey bound
on the unknown solution is derived from the supplied initial bound.
Lower bounds on the analyticity radius were obtained in
\cite{Panizzi2012}. Here the energy estimate is chosen for uniformity
in the Galerkin dimension and explicit dependence on the input bounds;
no optimality of the radius is claimed. These properties determine the
Fourier cutoff and the bit-cost of the finite system.

We briefly outline the proof of Theorem~\ref{thm:kg-gevrey-ptime}.
In Section~\ref{subsect:2.1}, we establish a Gevrey energy estimate
\eqref{eq:kg-uniform-gevrey} for the Fourier--Galerkin approximations
of the solution, uniformly in the Galerkin dimension.
In Section~\ref{subsect:2.2}, we use this estimate to prove the existence,
smoothness, and uniqueness of the solution and to obtain an explicit
bound on the number of Fourier modes needed to achieve the prescribed
accuracy. An important feature of the resulting bound
\eqref{eq:kg-cutoff} is that it is polynomial in the parameters
from Eq.~\eqref{eq:kg-complexity-parameters}.

The remaining part of the proof deals with the computational
complexity of solving the resulting finite-dimensional system.
In Section~\ref{subsec:fourier-access}, we show how to approximate the Fourier coefficients
of the initial data using the given point-evaluation oracles
(Lemma~\ref{lem:fourier-access}).
In Section~\ref{subsect:2.4}, we develop a Taylor method for solving the Galerkin
system and establish a polynomial bound on the number of bit
operations required by the method
(Proposition~\ref{prop:galerkin-bit-algorithm}).
In Section~\ref{subsec:assembly-ptime}, we combine these results to complete the proof
of Theorem~\ref{thm:kg-gevrey-ptime}, including the case where the
query time is supplied by a Cauchy name.
Finally, Section~\ref{subsect:2.6} discusses two extensions of the theorem,
concerning small-amplitude initial data and higher defocusing powers.

\subsection{A uniform Gevrey energy bound}\label{subsect:2.1}

The Fourier estimate
\begin{equation}\label{eq:kg-l1-h1}
 \|\widehat v\|_{\ell^1}\leq2\|v\|_{H^1}
\end{equation}
follows from Cauchy--Schwarz and
$\sum_{k\in\mathbb Z}(1+k^2)^{-1}<4$; it also gives
$\|v\|_\infty\leq2\|v\|_{H^1}$. Since $0<a\leq1$, we have
$|k_1+k_2+k_3|^a\leq|k_1|^a+|k_2|^a+|k_3|^a$.
For a related commutator estimate for a nonlinear wave equation on
$\R^d$ with analytic data, see da Silva and Castro
\cite{daSilvaCastro2021}. Let $v$ be a trigonometric
polynomial and put $U=W_\sigma v$. The Fourier coefficients of
\[
 R_\sigma(v)=U^3-W_\sigma(v^3)
\]
are sums of products $\widehat U(k_1)\widehat U(k_2)\widehat U(k_3)$
multiplied by
\[
 1-e^{-\sigma (|k_1|^a+|k_2|^a+|k_3|^a-|k_1+k_2+k_3|^a)}.
\]
This factor is nonnegative and at most
$\sigma(|k_1|^a+|k_2|^a+|k_3|^a)$.
Young's convolution inequality, Eq.~\eqref{eq:kg-l1-h1}, and
$\||D|^aU\|_2\leq\|U\|_{H^1}$ therefore give
\begin{equation}\label{eq:kg-commutator}
 \|R_\sigma(v)\|_2
 \leq3\sigma\||D|^aU\|_2\|\widehat U\|_{\ell^1}^2
 \leq12\sigma\|U\|_{H^1}^3.
\end{equation}

Let $P_N$ retain the Fourier coefficients with $|k|\leq N$ and set
all others to zero. The Fourier--Galerkin approximation $u_N$ solves
\begin{equation}\label{eq:kg-galerkin}
 u_{N,tt}-u_{N,xx}+u_N+P_N(u_N^3)=0,\qquad
 (u_N,u_{N,t})(0)=(P_Nf,P_Ng).
\end{equation}
This is a finite system of ordinary differential equations. Its conserved
real energy is at least half the squared energy norm, so
its coordinates remain bounded and the solution exists for all real
times. To estimate Fourier decay, we fix $\sigma>0$, put
$U_N=W_\sigma u_N$, and define
\[
 \mathcal E_{\sigma,N}
 =\tfrac12\bigl(\|U_{N,t}\|_2^2+\|U_N\|_{H^1}^2\bigr)
  +\tfrac14\|U_N\|_4^4.
\]
The transformed equation is
\[
 U_{N,tt}-U_{N,xx}+U_N+P_N(U_N^3)
 =P_NR_\sigma(u_N).
\]
Because $P_N$ is self-adjoint and $U_{N,t}$ belongs to its range,
Eq.~\eqref{eq:kg-commutator} yields
\begin{equation}\label{eq:kg-energy-riccati}
 \frac{d}{dt}\mathcal E_{\sigma,N}
 \leq12\sigma\|U_{N,t}\|_2\|U_N\|_{H^1}^3
 \leq48\sigma\mathcal E_{\sigma,N}^2.
\end{equation}
The estimate is uniform in $N$. For the prescribed horizon $T$, set
\begin{equation}\label{eq:kg-explicit-radius}
 E_*=A^2+A^4,\qquad B=2A(1+A),\qquad
 \sigma=\min\left\{\sigma _0,\frac{1}{96E_*(1+T)}\right\}.
\end{equation}
The input bound and Eq.~\eqref{eq:kg-l1-h1} show
$\mathcal E_{\sigma,N}(0)\leq A^2/2+A^4\leq E_*$.
Integrating \eqref{eq:kg-energy-riccati} gives
\begin{equation}\label{eq:kg-uniform-gevrey}
 \sup_{0\leq t\leq T}\mathcal E_{\sigma,N}(t)\leq2E_*,
 \qquad
 \sup_{0\leq t\leq T}
 \|(u_N(t),u_{N,t}(t))\|_{\sigma,q}\leq B.
\end{equation}
Indeed $48\sigma E_*T<1/2$ and $2\sqrt{E_*}\leq B$.
Thus one value of $\sigma$ controls all approximations on $[0,T]$,
with $\sigma^{-1}$ polynomially bounded in $T,A,\sigma_0^{-1}$.
We call this Fourier-weight parameter the Gevrey radius. For $q=1$
it controls holomorphic extension to a strip; for $q>1$ this term
refers only to the stated Fourier weight, not to a holomorphic strip.

\subsection{An effective Galerkin cutoff}\label{subsect:2.2}

\noindent\textit{1. Galerkin comparison.}
Let $S(t)$ map initial data to the state at time $t$ for the linear
equation $w_{tt}-w_{xx}+w=0$. This operator preserves the energy norm:
each pair
$(\sqrt{1+k^2}\,\widehat w(k),\widehat w_t(k))$ undergoes a rotation
of angular frequency $\sqrt{1+k^2}$. Variation of constants for
$w_{tt}-w_{xx}+w=G$, with $Y=(w,w_t)$, gives
\begin{align*}
 Y(t)&=S(t)Y(0)+\int_0^t S(t-s)(0,G(s))\,ds,\\
 \|Y(t)\|_{\mathcal H}
 &\leq \|Y(0)\|_{\mathcal H}+\int_0^t\|G(s)\|_2\,ds .
\end{align*}
A mild solution of the cubic Cauchy problem is a continuous map
$Y=(w,v):[0,T]\to\mathcal H$ satisfying the preceding integral
identity with $Y(0)=(f,g)$ and $G=-w^3$. The integral is well-defined because
Eq.~\eqref{eq:kg-l1-h1} implies $w^3\in C([0,T];L^2)$.
For smooth solutions the identity is equivalent to the differential
equation and $v=w_t$.

Now let $M>N$.
The difference-of-cubes identity and Eq.~\eqref{eq:kg-l1-h1} imply
\[
 \|u_M^3-u_N^3\|_2\leq12B^2\|u_M-u_N\|_2.
\]
Subadditivity also gives
\[
 \|W_\sigma(u_N^3)\|_2
 \leq\|\widehat {W_\sigma u_N}\|_{\ell^1}^2
       \|W_\sigma u_N\|_2\leq4B^3.
\]
Consequently, the omitted part $(I-P_N)u_N^3$ has $L^2$-norm at most
$4B^3e^{-\sigma N^a}$; the corresponding bound with $M$ is no larger.
The difference between the initial states has energy norm at most
$Ae^{-\sigma_0 N^a}$. We apply the preceding integral estimate to
$u_M-u_N$, with the nonlinear difference and the two omitted parts
as forcing terms. Gronwall's inequality gives
\begin{equation}\label{eq:kg-cauchy-estimate}
 \sup_{0\leq t\leq T}
 \|(u_M,u_{M,t})-(u_N,u_{N,t})\|_{\mathcal H}
 \leq e^{12B^2T}(A+8B^3T)e^{-\sigma N^a}.
\end{equation}

\smallskip

\noindent\textit{2. Existence and smoothness.}
By Eq.~\eqref{eq:kg-cauchy-estimate}, the sequence
$(u_N,u_{N,t})_{N\geq1}$ is Cauchy in
$C([0,T];\mathcal H)$. Denote its limit by $(u,v)$.
To obtain higher regularity, fix an integer $r\geq1$.
For each approximation, the contribution of the modes $|k|>K$ to the
$H^r\times H^{r-1}$ norm is bounded by
\[
 B\sup_{|k|>K}(1+k^2)^{(r-1)/2}e^{-\sigma |k|^a},
\]
by Eq.~\eqref{eq:kg-uniform-gevrey}. This bound tends to zero as
$K\to\infty$, uniformly in $N$ and $t$. On the finitely many modes
$|k|\leq K$, convergence in $\mathcal H$ implies convergence in every
Sobolev norm. Combining the two bounds gives convergence in
$C([0,T];H^r\times H^{r-1})$ for every fixed $r$.
The omitted nonlinear terms tend to zero in $C([0,T];L^2)$, and
$u_N^3\to u^3$ there. We may therefore pass to the limit in the integral
equations. At higher Sobolev orders, continuity of multiplication gives
convergence of the nonlinear products as well. The limiting equations
then imply $u_t=v$ and $v_t=u_{xx}-u-u^3$. Repeated differentiation
proves smoothness in time and space. For each $t\in[0,T]$, Fatou's lemma applied to the weighted Fourier
sums gives $\|(u(t),u_t(t))\|_{\sigma,q}\leq B$ by the second
inequality in~\eqref{eq:kg-uniform-gevrey}.

\smallskip\noindent\textit{3. Uniqueness in the energy class.}
For two mild solutions $(u,u_t)$ and $(w,w_t)$ with the same data, put
$K_T=\max_{s\in[0,T]}\max\{\|u(s)\|_{H^1},\|w(s)\|_{H^1}\}$.
Continuity makes $K_T$ finite and Eq.~\eqref{eq:kg-l1-h1} bounds both
spatial supremum norms by $2K_T$. The difference-of-cubes identity
then gives $\|u^3-w^3\|_2\leq12K_T^2\|u-w\|_2$.
The integral estimate and Gronwall's inequality show that the two
solutions coincide. Hence the smooth solution constructed above is
unique even among mild solutions with continuous energy states.
Uniqueness makes the solutions on different finite horizons agree
on overlaps. Applying the same construction to $(f,-g)$ and
reversing time gives the solution for $t<0$. Thus we obtain a
global smooth solution with conserved real energy.

\smallskip\noindent\textit{4. Choice of cutoff.}
For requested error $2^{-n}$ one may take
\begin{equation}\label{eq:kg-cutoff}
 N=\max\left\{1,
 \left\lceil\left(
 \frac{n+4+12B^2T+A+8B^3T}{\sigma}
 \right)^q\right\rceil\right\}.
\end{equation}
By $e^x\geq x$ for $x\geq0$, the right-hand side of
Eq.~\eqref{eq:kg-cauchy-estimate} is then at most
$e^{-n-4}<2^{-n-2}$. For fixed $q$, this cutoff is polynomially bounded
in the parameters from Eq.~\eqref{eq:kg-complexity-parameters}.

\subsection{Computing Fourier coefficients with explicit error bounds}
\label{subsec:fourier-access}

The following lemma computes the initial Fourier coefficients from
point-evaluation oracles. Precision logarithms are to base two; their
ceilings are obtained by comparing rationals with powers of two.

\begin{lemma}\label{lem:fourier-access}
Fix an integer $s\geq1$. Suppose that a continuous real periodic function
$h$ is given by a point-evaluation oracle (as in
Definition~\ref{def:enriched-access}) and rational bounds
$A,\sigma_0$ such that
\[
 |\widehat h(k)|\leq A e^{-\sigma _0|k|^{1/s}},
 \quad \text{for }k\in\mathbb Z; \qquad A>0, \quad 0<\sigma _0\leq1.
\]
Then, given integers $N,m\geq1$, all coefficients $|k|\leq N$ can be
approximated with complex absolute error at most $2^{-m}$ using a number
of bit operations, oracle calls and query bits polynomial in
$N+m+A+\sigma _0^{-1}$ and the encoding lengths of the rational
parameters. The polynomial depends only on $s$.
\end{lemma}

\begin{proof}
The coefficient bound implies absolute and uniform convergence of the
Fourier series. Its sum is continuous and has the same Fourier
coefficients as $h$. Uniqueness in $L^2$ and continuity therefore
imply that the sum agrees with $h$ everywhere.
All fixed-order differentiated series converge
absolutely as well, so $h$ is smooth. These facts justify the sampling
identity below and the derivative estimate in the appendix.

We put $C_s=2+2^{s+1}s!$. For every integer $R\geq1$,
\begin{align}
 \sum_{|k|\geq R}e^{-\sigma _0|k|^{1/s}}
 &\leq 2e^{-\sigma _0R^{1/s}}
       +2\int_R^\infty e^{-\sigma _0x^{1/s}}\,dx \notag\\
 &\leq C_s\sigma _0^{-s}
       e^{-(\sigma _0/2)R^{1/s}}.
 \label{eq:explicit-gevrey-tail}
\end{align}
Indeed, for the second inequality, factor out
$e^{-(\sigma _0/2)R^{1/s}}$ and use
$\int_0^\infty e^{-(\sigma _0/2)x^{1/s}}dx
=s!(2/\sigma _0)^s$.

We choose
\begin{equation}\label{eq:fourier-grid-choice}
 \begin{split}
 Z&=m+4+\left\lceil\log_2(1+A C_s\sigma _0^{-s})\right\rceil,\\
 R&=\left\lceil(2Z/\sigma _0)^s\right\rceil,
 \qquad J_{\rm F}=2(N+R+1).
 \end{split}
\end{equation}
We sample $h$ at $J_{\rm F}$ equally spaced points, i.e., we consider the values of $h$ at the points
\[
 x_j=\frac{2\pi j}{J_{\rm F}},\qquad j=0,\ldots,J_{\rm F}-1.
\] 
Absolute convergence of the
Fourier series allows interchange of the sums, and summing the roots
of unity gives
\[
 \frac{1}{J_{\rm F}}\sum_{j=0}^{J_{\rm F}-1}h(2\pi j/J_{\rm F})e^{-2\pi i k j/J_{\rm F}}
 =\sum_{\ell\in\mathbb Z}\widehat h(k+\ell J_{\rm F}).
\]
If $|k|\leq N$ and $\ell\ne0$, then $|k+\ell J_{\rm F}|\geq J_{\rm F}-N\geq R$.
Thus the terms with $\ell\ne0$, which constitute the aliasing error,
have total absolute value at most
$A C_s\sigma _0^{-s}e^{-Z}\leq2^{-m-4}$ by
Eq.~\eqref{eq:explicit-gevrey-tail}.

Appendix~\ref{app:fourier-rounding} chooses a polynomially bounded
working precision for the sample points $x_j$, complex exponentials, and
final rounding; their errors sum to less than $2^{-m}-2^{-m-4}$.
There are $J_{\rm F}$ oracle calls (to the point-evaluation oracle) and $O(J_{\rm F}(N+1))$ summands.
Since $J_{\rm F}$ is polynomial in the stated parameters for fixed $s$,
this proves the bit-cost bound.
\end{proof}

Conversely, under the same Fourier decay assumption, a
point-evaluation oracle for $h$ can be obtained from an oracle
providing approximations to the Fourier coefficients of $h$.
More precisely, suppose that an oracle, given a binary integer
$k$ and a unary request $1^b$, returns integers $a,c$ such that
$|\widehat h(k)-2^{-b}(a+ic)|\leq2^{-b}$. Under the same supplied
decay bound, evaluation of $h$ has external bit-cost polynomial in
$m+A+\sigma_0^{-1}$ and the encoding lengths of the rational parameters
and the argument, with polynomially
many oracle queries of polynomial length and precision. The internal
bit-cost of the coefficient oracle is additional; a polynomial-time
coefficient evaluator gives the corresponding total bound.
To evaluate $h$ at a dyadic argument to error $2^{-m}$,
choose $R$ as in Eq.~\eqref{eq:fourier-grid-choice}
and sum the terms with $|k|<R$. It suffices to approximate each
coefficient and complex exponential to
$m+O(\log(R+1)+\log(1+H_0))$ bits, where $H_0$ is the bound on
$\|h\|_\infty$ in Appendix~\ref{app:fourier-rounding}.
The error in the retained terms is bounded by summing their individual
errors, and Eq.~\eqref{eq:explicit-gevrey-tail} bounds the omitted terms. 
Compute the retained sum to within $2^{-m-2}$ and round its real
part to the nearest multiple $z2^{-m}$ of $2^{-m}$. Return the
integer $z$. The total error is at most
$2^{-m-4}+2^{-m-2}+2^{-m-1}<2^{-m}$.

\subsection{A rational Taylor algorithm in growing dimension}\label{subsect:2.4}
\label{subsec:galerkin-arithmetic}

Each time-step uses a Taylor polynomial computed by exact rational
arithmetic, followed by one dyadic rounding per coordinate. We bound
both the operation count and the lengths of the integer operands.

Write $z_k=\widehat u_N(k)$ and $v_k=\widehat u_{N,t}(k)$. The Galerkin
equations are
\begin{equation}\label{eq:fourier-coordinate-ode}
 \dot z_k=v_k,\qquad
 \dot v_k=-(1+k^2)z_k
       -\sum_{\substack{k_1+k_2+k_3=k\\|k_j|\leq N}}
            z_{k_1}z_{k_2}z_{k_3},\qquad |k|\leq N.
\end{equation}
Split each complex coordinate into real and imaginary parts, retaining
all indices $-N,\ldots,N$. This gives an integer-coefficient polynomial
vector field $F_N$ of total degree at most three in
$d_N=4(2N+1)$ real coordinates. Real initial data satisfy conjugate
symmetry, $z_{-k}=\overline{z_k}$ and $v_{-k}=\overline{v_k}$;
we retain these redundant coordinates to use one uniform index set.
For each component of $\dot v_k$, at most $(2N+1)^2$ triples occur in
the cubic sum. Splitting each product into real and imaginary parts
introduces at most four monomials in that component. Including the
linear term, the sum of the absolute values of its coefficients is at
most $1+N^2+4(2N+1)^2\leq17(N+1)^2$.
For each component of $\dot z_k$ this sum is one. A common upper bound is
\begin{equation}\label{eq:coefficient-majorant}
 C_N=32(N+1)^2.
\end{equation}
The bound remains valid whether repeated monomials are stored separately
or combined. For each $k$, enumerate $k_1,k_2$ and retain those pairs
for which $k-k_1-k_2\in[-N,N]$. Constructing the full list takes
$O((N+1)^3)$ operations on indices of $O(\log(N+1))$ bits.

\begin{lemma}\label{lem:rational-taylor}
For a rational parameter $B\geq0$ define
\[
 H_{\rm T}=B+2,\quad F=C_N(B+3)^3,\quad
 L=3C_N(B+3)^2,\quad \rho=(4F)^{-1}.
\]
Let $P,m\geq0$ be integers and let $y\in(2^{-P}\mathbb Z)^{d_N}$
satisfy $\|y\|_\infty\leq B+1$. We represent $y$ by the integer
vector $2^P y$. Let $0\leq\delta\leq\rho/2$ be rational.
Denote by $\Phi_s(y)$ the solution of $Y'=F_N(Y)$ with $Y(0)=y$.
Then $\Phi_s(y)$ extends holomorphically to complex times $|s|<\rho$ and has maximum
norm at most $H_{\rm T}$ there. Its Taylor polynomial
$\mathcal T_m(y,\delta)$ of degree $m$, evaluated at time $\delta$,
satisfies
\begin{equation}\label{eq:taylor-remainder-v2}
 \|\Phi_\delta(y)-\mathcal T_m(y,\delta)\|_\infty
 \leq H_{\rm T}2^{-m}.
\end{equation}
In addition, the vector $\mathcal T_m(y,\delta)$ can be computed exactly using a
number of bit operations polynomial in $N,m,P$, the encoding lengths of
$\delta,B$, and $\log(B+3)$.
\end{lemma}

\begin{proof}
Allow the coordinates of $Y$ to be complex, and consider the product
of discs defined by $\|Y\|_\infty\leq B+3$. The coefficient bound
\eqref{eq:coefficient-majorant} gives
\[
 \|F_N(Y)\|_\infty\leq F,\qquad
 \|DF_N(Y)\|_{\infty\to\infty}\leq L\leq F.
\]
On the Banach space of continuous functions on $|s|\leq\rho$,
holomorphic in the interior, consider
$Y(s)\mapsto y+\int_0^sF_N(Y(\zeta))\,d\zeta$.
The closed ball $\sup_s\|Y(s)-y\|_\infty\leq1$ is invariant, since
$\rho F=1/4$, and the map contracts by at most $\rho L\leq1/4$.
The fixed point is the holomorphic solution, with distance at most
$1/4$ from $y$ and norm at most $B+5/4<H_{\rm T}$.
Writing $Y(s)=\sum_{k\geq0}a_ks^k$, Cauchy's coefficient estimate gives
$\|a_k\|_\infty\leq H_{\rm T}\rho^{-k}$.
Since $\delta/\rho\leq1/2$, the sum of the terms of order greater
than $m$ is at most $H_{\rm T}2^{-m}$, as required.

To compute these coefficients, substitute the Taylor series into
$Y'=F_N(Y)$ and compare coefficients. For each monomial of $F_{N,i}$
fix its ordered list of variable indices $j_1,\ldots,j_e$, where
$0\leq e\leq3$, and its integer coefficient $c$. Set $a_0=y$ and,
successively for $k=0,\ldots,m-1$, compute
\begin{equation}\label{eq:taylor-recurrence-v2}
 a_{k+1,i}=\frac1{k+1}
  \sum_{\text{monomials }cY_{j_1}\cdots Y_{j_e}}
  c\!\sum_{k_1+\cdots+k_e=k}
          a_{k_1,j_1}\cdots a_{k_e,j_e}.
\end{equation}
An empty product is one for $k=0$ and contributes zero for $k>0$.
Finally evaluate $\sum_{k=0}^m a_k\delta^k$ by Horner's rule.
There are at most $(m+2)^2$ tuples in an inner sum. An upper bound on
the number of scalar rational operations, including Horner evaluation,
is $10d_N C_N(m+2)^3$.

To bound their bit cost, put $D=2^P$. Induction in
\eqref{eq:taylor-recurrence-v2} shows that every component of $a_k$ has
denominator dividing
\begin{equation}\label{eq:taylor-denominator}
 D^{2k+1}k!.
\end{equation}
Indeed, for a product with $e\leq3$ and
$k_1+\cdots+k_e=k$, its denominator divides
$D^{2k+e}\prod_\nu k_\nu!$, which divides $D^{2k+3}k!$;
division by $k+1$ gives the asserted divisor for $a_{k+1}$.
The same denominator bound applies to partial sums. Cauchy's estimate
bounds their magnitudes and therefore their numerator lengths.
Appendix~\ref{app:taylor-bit-lengths} gives the bounds through Horner
evaluation, showing that every operation uses polynomially many bits.
\end{proof}

The next result gives an algorithm for computing the Galerkin solution.

\begin{proposition}
\label{prop:galerkin-bit-algorithm}
Let $N\geq1$ be an integer and $B\geq0$, $T\geq0$ be rational.
Suppose that the initial Fourier coordinates can be approximated to any
requested dyadic precision and that the solution of
Eq.~\eqref{eq:fourier-coordinate-ode} has coordinate maximum norm at most
$B$ on $[0,T]$. Then, given rational $t\in[0,T]$ and an integer $r\geq2$,
one can compute all coordinates at time $t$ to maximum-norm error
$2^{-r}$ with cost polynomial in $N,r,T,B$ and the input encoding
lengths. The cost of accessing the initial coordinates is additional.
\end{proposition}

\begin{proof}
We use $F,L,H_{\rm T}$ from Lemma~\ref{lem:rational-taylor}, and set
\begin{equation}\label{eq:global-taylor-parameters}
 \begin{split}
 J_0&=\max\{1,\lceil8FT\rceil\},\qquad
       \delta=t/J_0,
       \qquad E=\lceil2LT\rceil,\\
 P&=r+E+\lceil\log_2(J_0+1)\rceil+4,\\
 m&=P+\lceil\log_2(H_{\rm T}+1)\rceil.
 \end{split}
\end{equation}
Compute $y_0\in(2^{-P}\mathbb Z)^{d_N}$ with coordinate error
at most $2^{-P}$. At every step compute
$\mathcal T_m(y_j,\delta)$ by the exact rational algorithm, then round
each coordinate to the nearest multiple of $2^{-P}$ to obtain $y_{j+1}$.
This contributes at most $2^{-P}$ in maximum norm at each step.

Let $Y(s)$ be the exact solution and
$e_j=\|y_j-Y(j\delta)\|_\infty$. We prove inductively that the
approximate states stay within the bounds of the preceding lemma.
If $e_j\leq1/4$, then $\|y_j\|_\infty\leq B+1$.
Both the solution starting at $y_j$ and the exact solution
$Y(j\delta+\cdot)$ stay in the region where the derivative bound is
$L$. Gronwall's inequality, followed by the Taylor and rounding
estimates, gives
\[
 e_{j+1}\leq e^{L\delta}e_j+H_{\rm T}2^{-m}+2^{-P}
            \leq e^{L\delta}e_j+2^{1-P}.
\]
Consequently
\begin{equation}\label{eq:taylor-global-error}
 e_j\leq e^{LT}(1+2j)2^{-P}
       \leq 2^E(1+2J_0)2^{-P}<2^{-r-3},
       \qquad 0\leq j\leq J_0.
\end{equation}
Here $e^{LT}\leq2^{2LT}\leq2^E$.
Since $r\geq2$, this implies $e_j<1/4$ and closes the induction:
the local lemma applies at every approximate state produced by the
algorithm.

The number of steps $J_0$, the Taylor degree $m$, and the working
precision $P$ are polynomially bounded in the stated numerical parameters. The encoding length of $\delta=t/J_0$ is bounded by the
encoding length of $t$ plus $O(\log(J_0+1))$.
Lemma~\ref{lem:rational-taylor} bounds the number of operations in each of
the $J_0$ steps. The initial approximation need only be supplied once,
to precision $P+O(1)$. This proves the asserted bit bound.
\end{proof}

The proof of Proposition~\ref{prop:galerkin-bit-algorithm} extends to polynomial vector fields
of any fixed degree.

\begin{corollary}
\label{cor:fixed-degree-taylor}
Fix an integer $d\geq1$. Let $\mathcal F\colon\mathbb R^D\to\mathbb R^D$
be a polynomial vector field of total degree at most $d$, given by
a list of $\ell_{\rm mon}$ monomials with rational coefficients.
Consider the initial value problem
\[
 Y'=\mathcal F(Y),\qquad Y(0)=y_{\rm in},
\]
where $y_{\rm in}$ is given by a Cauchy name. Let $T\geq0$ be rational.
Suppose that rational bounds $K,R\geq1$ are given. For each
component of $\mathcal F$, assume that the sum of the absolute
values of its coefficients as listed is at most $K$. Assume also
that $\|Y(s)\|_\infty\leq R$ for $s\in[0,T]$.

Given a rational $t\in[0,T]$ and an integer $r\geq2$, the algorithm
of Proposition~\ref{prop:galerkin-bit-algorithm}, with the modifications
below, computes a dyadic vector $y$ satisfying
$\|Y(t)-y\|_\infty\leq2^{-r}$. The number of bit operations is
polynomial in $D,\ell_{\rm mon},K,R,T,r$ and the encoding lengths
of the rational inputs, including the coefficients. This bound
excludes the time taken by the oracle to produce the requested
approximation to $y_{\rm in}$. The polynomial may depend on $d$.
\end{corollary}

\begin{proof}
Put
\[
 H_{\rm T}=R+2,\qquad L=dK(R+3)^{d-1},\qquad
 F=K(R+3)^d+L,\qquad \rho=(4F)^{-1}.
\]
On the complex polydisc $\|Y\|_\infty\leq R+3$ we have
$\|\mathcal F(Y)\|_\infty\leq F$ and
$\|D\mathcal F(Y)\|_{\infty\to\infty}\leq L\leq F$.
Thus the contraction argument of Lemma~\ref{lem:rational-taylor}
applies, and the parameter choices in~\eqref{eq:global-taylor-parameters}
and the error estimate~\eqref{eq:taylor-global-error} remain valid.

For the coefficient recurrence, a monomial now has at most
$\binom{m+d-1}{d-1}\leq(m+d)^{d-1}$ index tuples. Let $D_{\rm coef}$ be a common
positive integer denominator of all coefficients; the product of their
individual denominators suffices, and its binary length is bounded by
the sum of their encoding lengths. If the coordinates at the start of
the step have common denominator $U=2^P$, the analogue of
\eqref{eq:taylor-denominator} is
\[
 k!\,D_{\rm coef}^k U^{1+(d-1)k}.
\]
Indeed a product of $e\leq d$ factors at total Taylor order $k$ has
denominator dividing
\[
 k!D_{\rm coef}^kU^{e+(d-1)k}.
\]
Multiplication by one vector-field coefficient and division by $k+1$
gives the stated bound at order
$k+1$. Each coefficient sum contains at most $\ell_{\rm mon}(m+d)^{d-1}$
products, each with at most $d$ Taylor coefficients. Cauchy's estimate
bounds the absolute values, and the displayed common denominator bounds
the denominator lengths. The resulting bit-length estimate has the
additional term $m\operatorname{bits}(D_{\rm coef})$.
Since $d$ is fixed, both the bit lengths and the operation count remain
polynomial in the stated parameters.
\end{proof}

\subsection{The solution algorithm and its modulus of continuity in time}
\label{subsec:assembly-ptime}

We now complete the proof of Theorem~\ref{thm:kg-gevrey-ptime}.
Choose $B,\sigma,N$ by
Eqs.~\eqref{eq:kg-explicit-radius} and \eqref{eq:kg-cutoff}.
The exact Fourier coordinates satisfy the bound $B$ required by
Proposition~\ref{prop:galerkin-bit-algorithm}, since the weighted energy
norm bounds every Fourier coefficient and hence every real or imaginary
part. Set
\[
 C_{\mathcal H}=4(N+1)^2,\qquad
 r=n+4+\lceil\log_2 C_{\mathcal H}\rceil,
\]
and choose the remaining precision parameters by
Eq.~\eqref{eq:global-taylor-parameters}. For each $k$, the corresponding
single term of the squared norm in Eq.~\eqref{eq:kg-input-gevrey} gives
\[
 e^{\sigma_0|k|^a}
 \bigl((1+k^2)|\widehat f(k)|^2+|\widehat g(k)|^2\bigr)^{1/2}
 \leq A.
\]
Thus both Fourier coefficient sequences satisfy the decay bound
of Lemma~\ref{lem:fourier-access} with $s=q$. Apply the lemma to
$f$ and $g$ with precision parameter $P+3$, and round the real and imaginary parts
to multiples of $2^{-P}$. The initial error in each real coordinate
is at most $2^{-P-3}+2^{-P-1}<2^{-P}$.

Let $\widetilde z_k,\widetilde v_k$ be the final output. Restore
conjugate symmetry by applying the following replacement simultaneously
for all $k$ in each coefficient array:
\[
 \widetilde z_k\longmapsto
 \frac{\widetilde z_k+\overline{\widetilde z_{-k}}}{2},
\]
and similarly for $v$. In particular the zero modes become real.
Since the exact arrays have conjugate symmetry, this averaging
does not increase the maximum error over all real and imaginary
coordinates.
The resulting arrays define real trigonometric polynomials $p_n^u,p_n^v$.
If every real coordinate has error at most $\eta$, Parseval's identity
gives
\begin{align*}
 \|(u_N,u_{N,t})-(p_n^u,p_n^v)\|_{\mathcal H}^2
 &\leq2\eta^2\sum_{|k|\leq N}(k^2+2)\\
 &\leq C_{\mathcal H}^2\eta^2.
\end{align*}
Indeed the sum in the first line equals
$(2N+1)\bigl(N(N+1)/3+2\bigr)$ and grows as $N^3$.
The integer $C_{\mathcal H}$ is a convenient upper bound for the square
root of twice this sum. Thus the numerical error is at most $2^{-n-4}$,
even using the weaker
bound $\eta\leq2^{-r}$ in the proposition. The Fourier truncation error
is below $2^{-n-2}$ by Eqs.~\eqref{eq:kg-cauchy-estimate} and
\eqref{eq:kg-cutoff}. Their sum is less than $2^{-n-1}$. This also leaves sufficient accuracy
for the approximation of a real input time described below.

The parameters use only rational arithmetic, fixed integer powers,
ceilings, and binary-length bounds. In particular
\[
 \sigma^{-1}\leq\sigma _0^{-1}+96(A^2+A^4)(1+T),
\]
so $N,J_0,P,m$ and the Fourier sampling bounds are polynomial in the parameters
from Eq.~\eqref{eq:kg-complexity-parameters}. The rational-arithmetic estimates
then give the same form of bit-cost bound, including the explicit output
arrays of length polynomial in $N$ and $P$.

For a Cauchy-name input time, we use a bound on the time derivative
of the energy state to determine the required input precision.
Set $Q=(q/\sigma)^q$; then
$\sup_{x\geq0}xe^{-\sigma x^{1/q}}\leq Q$.
The weighted energy bound implies
$\|u_t\|_{H^1}\leq(1+Q)B$ and
$\|u_{xx}\|_2\leq QB$. Also
$\|u^3\|_2\leq4B^3$. Therefore the equation gives
\begin{equation}\label{eq:explicit-time-modulus-v2}
 \sup_{0\leq s\leq T}
 \|(u_t,u_{tt})(s)\|_{H^1\times L^2}
 \leq D_T:=4(1+Q)(B+B^3).
\end{equation}
Read a dyadic approximation to $t$ with error at most
$2^{-n-3}/(1+D_T)$. If it lies outside $[0,T]$, replace it by the nearer
endpoint. The resulting argument is rational and is no farther from
$t$. Run the rational-time algorithm at this argument. By
Eq.~\eqref{eq:explicit-time-modulus-v2}, the additional error is at most
$2^{-n-3}$. The requested precision of the time approximation is
$n+3+\lceil\log_2(1+D_T)\rceil$, which is polynomially bounded in the
stated parameters. This completes the proof for both representations
of the query time. Theorem~\ref{thm:kg-gevrey-ptime} is proved.

\subsection{Two extensions of the theorem}\label{subsect:2.6}

First, we discuss uniform Gevrey control for small-amplitude data.

\begin{corollary}
\label{cor:kg-small-amplitude}
Fix profiles $(f_*,g_*)$ supplied by point-evaluation oracles as
in Definition~\ref{def:enriched-access}, with rational bounds
$A_*>0$ and $0<\sigma_0\leq1$ satisfying
\[
\|(f_*,g_*)\|_{\sigma _0,q}\leq A_*.
\]
For rational $0<\epsilon\leq1$ and data
$(f,g)=\epsilon(f_*,g_*)$, the theorem gives an
algorithm with the error guarantee of Theorem~\ref{thm:kg-gevrey-ptime}
through time $T=c\epsilon^{-2}$, for fixed rational $c>0$.
Its cost is polynomial in $n,\epsilon^{-1},A_*,\sigma_0^{-1}$ and the
input lengths, with the cost of evaluating the profiles accounted for
as in that theorem. The lower bound on the Gevrey radius is independent
of $\epsilon$ on this interval.
\end{corollary}

Indeed, apply Theorem~\ref{thm:kg-gevrey-ptime} with $A=\epsilon A_*$. To answer a query for
$\epsilon f_*$ at precision $m$, query $f_*$ at precision $m+1$,
multiply the resulting dyadic approximation by $\epsilon$, and round
to the nearest multiple of $2^{-m}$. Since $0<\epsilon\leq1$, the
total error is at most $2^{-m}$. The same procedure applies to $g_*$.
We have $E_*\leq\epsilon^2(A_*^2+A_*^4)$, so
$E_*(1+c\epsilon^{-2})\leq(1+c)(A_*^2+A_*^4)$ in
Eq.~\eqref{eq:kg-explicit-radius}. Thus the lower bound for $\sigma$ is
uniform in $\epsilon$ on these intervals. The solution itself exists
for all real times; the restriction here concerns the uniform Fourier
decay estimate. The cost bound is polynomial in $\epsilon^{-1}$ and
need not be polynomial in its logarithm.

Now we consider higher fixed defocusing powers.

\begin{corollary}
\label{cor:kg-higher-power}
For every fixed integer $p\geq1$, the same parameterized polynomial-time
conclusion holds for
\[
 u_{tt}-u_{xx}+u+u^{2p+1}=0.
\]
The constants and polynomial degrees may depend on $p,q$.
For data $(f,g)=\epsilon(f_*,g_*)$, with $0<\epsilon\leq1$ and
fixed profiles satisfying the Gevrey bound in
Corollary~\ref{cor:kg-small-amplitude}, the Gevrey radius has a
positive lower bound independent of $\epsilon$ through times of
order $\epsilon^{-2p}$.
\end{corollary}

\begin{proof}
We first work with the Fourier--Galerkin approximation $u_N$ and
suppress the subscript $N$ in the energy estimate. All bounds in
this estimate are uniform in $N$.
For this pure power the calculation of
Eq.~\eqref{eq:kg-commutator} has $2p+1$ factors. It yields
\[
 \| (W_\sigma u)^{2p+1}-W_\sigma(u^{2p+1})\|_2
 \leq(2p+1)2^{2p}\sigma\|W_\sigma u\|_{H^1}^{2p+1}.
\]
Use the positive modified energy with potential
$\|W_\sigma u\|_{2p+2}^{2p+2}/(2p+2)$. Then
\[
 \mathcal E_\sigma'\leq c_p\sigma\mathcal E_\sigma^{p+1},
 \qquad c_p=(2p+1)2^{3p+1}.
\]
Its initial value is at most
$E_*=A^2+2^{2p}A^{2p+2}$. We choose
\[
 \sigma=\min\left\{\sigma_0,
 \frac1{2^{p+2}c_pE_*^p(1+T)}\right\}.
\]
As long as $\mathcal E_\sigma\leq2E_*$, its derivative is at most
$E_*/(2(1+T))$. Starting from $\mathcal E_\sigma(0)\leq E_*$,
it cannot reach $2E_*$ before time $T$, since the integrated increase
would be less than $E_*/2$. The weighted energy norm is therefore at
most $2\sqrt{E_*}\leq2(A+2^pA^{p+1})$.
Set $B=2(A+2^pA^{p+1})$ in this proof. 
By subadditivity of $|k|^{1/q}$ and \eqref{eq:kg-l1-h1},
\[
 \|W_\sigma(u_N^{2p+1})\|_2
 \leq \|\widehat{W_\sigma u_N}\|_{\ell^1}^{2p}
       \|W_\sigma u_N\|_2
 \leq 2^{2p}B^{2p+1}.
\]
Consequently,
\[
 \|(I-P_N)u_N^{2p+1}\|_2
 \leq 2^{2p}B^{2p+1}e^{-\sigma N^{1/q}}.
\]
The Lipschitz constant in the comparison argument is bounded by
$(2p+1)(2B)^{2p}$. Thus the argument of Section~\ref{subsect:2.2} gives a
Fourier cutoff polynomially bounded in the parameters
in~\eqref{eq:kg-complexity-parameters} for fixed $p$ and $q$.

For each output mode, the first $2p$ input indices determine the last.
After separation into real and imaginary parts, each product contributes
at most $2^{2p}$ terms per real coordinate. Hence the full list contains
$O_p((N+1)^{2p+1})$ terms, and in
Corollary~\ref{cor:fixed-degree-taylor} we may take
\[
 d=2p+1,\qquad R=\max\{1,B\},\qquad
 K=1+N^2+2^{2p}(2N+1)^{2p}.
\]
The list can be generated in polynomial time by enumerating the
indices. Lemma~\ref{lem:fourier-access} and
Corollary~\ref{cor:fixed-degree-taylor} now give the claimed bound
for rational query times. Since $\|u^{2p+1}\|_2\leq(2B)^{2p}B$,
the argument of Section~\ref{subsec:assembly-ptime} for a time given
by a Cauchy name applies with
\[
 D_{T,p}=2(1+Q)B+2^{2p}B^{2p+1},\qquad Q=(q/\sigma)^q,
\]
in place of $D_T$ in~\eqref{eq:explicit-time-modulus-v2}.

Finally, let $0<\epsilon\leq1$ and put $A=\epsilon A_*$ and
$T=c\epsilon^{-2p}$, where $c>0$ is fixed. Then
\[
 E_*^p(1+T)
 \leq(\epsilon^{2p}+c)(A_*^2+2^{2p}A_*^{2p+2})^p
 \leq(1+c)(A_*^2+2^{2p}A_*^{2p+2})^p.
\]
The resulting lower bound on the Gevrey radius is independent of
$\epsilon$. For rational $\epsilon$ and fixed rational $c$, the
rescaling of the data oracles is the same as in
Corollary~\ref{cor:kg-small-amplitude}. Substituting $T=c\epsilon^{-2p}$
in the polynomial bound proves the asserted complexity estimate.
\end{proof}

\section{Polynomial semilinear transport with a counting oracle}
\label{sec:transport-v2}

We now fix the equation, the initial functions, and a finite time interval,
as in \cite[Question~2]{KPSZ2023}, and study pointwise evaluation of the
solution. Iteration of the characteristic integral equation expresses a
solution value as a sum of iterated integrals. On a sufficiently short
interval, we truncate this sum by counting occurrences of monomials from
the right-hand side. To reach the prescribed final time, we repeat the
construction on finitely many intervals. Substituting the earlier
expansions into the later ones produces a finite sum which can be
represented by ordered trees.

We will show that each such tree has a description of polynomial length
in the requested precision. A deterministic polynomial-time algorithm
can then evaluate its integrand at a rational quadrature point. A
nondeterministic polynomial-time machine counts the positive and
negative contributions separately, so two queries to one counting
function suffice to approximate the sum.

The number $J$ of time intervals is fixed by the equation, the final
time, and a bound for the solution. If $k_{\max}$ is the truncation
order and $d$ bounds the total degree of the right-hand side, the number of
vertices in an expanded tree is at most $2(dk_{\max}+2)^J$. Thus the
polynomial degree of the resulting cost bound can depend on $J$.
All constants describing the fixed solution, including a bound for its
size, may be incorporated into the algorithm; they are not required as
additional inputs.

Fix rational velocities $c_1,\ldots,c_m$ and a polynomial map
$F:\R^m\to\R^m$ with rational coefficients. Write its components in
canonical monomial form
\begin{equation}\label{eq:transport-monomials-v2}
 F_i(w)=\sum_{\alpha\in\mathcal A_i}a_{i,\alpha}w^\alpha.
\end{equation}
Here $\mathcal A_i$ is a finite ordered set of distinct multi-indices
$\alpha\in\N^m$, $w^\alpha=\prod_{j=1}^m w_j^{\alpha_j}$, and every
listed coefficient $a_{i,\alpha}$ is nonzero. An empty set represents
the zero component. Write $|\alpha|=\sum_j\alpha_j$. For each monomial,
fix the nondecreasing list $(j_1,\ldots,j_{|\alpha|})$ in which $j$
appears exactly $\alpha_j$ times, so that
$w^\alpha=w_{j_1}\cdots w_{j_{|\alpha|}}$ with a specified order of
factors. We use
$d=\max(1,\max_{i,\alpha}|\alpha|)$, and set $d=1$ when all the
sets $\mathcal A_i$ are empty. Constant and linear monomials are allowed
throughout.

\begin{theorem}\label{thm:transport-counting}
Fix a positive rational $T$, the preceding polynomial system, and
periodic Lipschitz functions $z_i^0$ that are polynomial-time computable.
Suppose that
\begin{equation}\label{eq:transport-general}
 \partial_t z_i+c_i\partial_xz_i=F_i(z),\qquad
 z_i(0,x)=z_i^0(x),\qquad x\in\T,
\end{equation}
has a bounded classical solution on $[0,T]\times\T$, with continuous
first derivatives on this closed cylinder.
Then every component of $(t,x)\mapsto z(t,x)$ is computable in
$\FP^{\#\mathrm P}$ on $[0,T]\times\T$. More precisely, an
approximation with error at most $2^{-n}$ can be computed using
deterministic polynomial time and two nonadaptive queries to one fixed
$\#\mathrm P$ function.

The polynomial bound may depend on the fixed equation, $T$, a
solution bound, the initial Lipschitz bounds, and the algorithms
computing the initial functions. Only $(t,x)$ and $n$ vary; polynomial
dependence on a variable final time is not asserted.
\end{theorem}

Definition~\ref{def:real-model} permits polynomially many adaptive
counting queries. The conclusion here is stronger: both query inputs
are prepared before either answer is read.

The proof has four parts: a convergent expansion on short intervals (Section~\ref{subsect:3.1}),
a finite encoding of the expanded terms (Section~\ref{subsect:3.2}), bounds for their integrands (Section~\ref{subsect:3.3}),
and a counting algorithm for the resulting quadrature sum (Section~\ref{subsect:3.4}). In Subsection~\ref{subsect:3.5}, we apply 
the discussed techniques to the defocusing cubic Klein--Gordon equation.

We use maximum norms for vectors and uniform maximum norms for
functions of $(t,x)$. Fix an integer $B\geq1$ such that
$\|z\|_\infty\leq B$, and put
\begin{equation}\label{eq:counting-constants-v2}
\begin{split}
 M_{\rm tr}&=2(B+2),\\
 A_F&=\max_i\sum_{\alpha\in\mathcal A_i}
           |a_{i,\alpha}|M_{\rm tr}^{|\alpha|},\\
 L&=\max_i\sum_{\alpha\in\mathcal A_i}
           |a_{i,\alpha}|\,|\alpha|M_{\rm tr}^{|\alpha|-1},\\
 h&=\frac{1}{8(1+A_F+L)},\qquad
 J=\max\{1,\lceil T/h\rceil\}.
\end{split}
\end{equation}
The contribution of a constant monomial to $L$ is zero.
On the complex polydisc $\|w\|_\infty\leq M_{\rm tr}$, the
numbers $A_F$ and $L$ bound $\|F(w)\|_\infty$ and the induced
matrix norm of $DF(w)$, respectively. In particular, $L$ is a
Lipschitz bound there.

\subsection{Expansion on a short interval and repeated approximation}\label{subsect:3.1}

\begin{lemma}
\label{lem:local-counting-v2}
Let $0\leq\tau\leq h$ and let $v$ be a continuous periodic
initial function with $\|v\|_\infty\leq B+1$. Denote by $\Phi_s(v)$
the continuous solution of the characteristic integral equation at
time $s$. Then there are continuous functions $V_k$ on
$[0,\tau]\times\T$ such that
\[
 \Phi_s(v)=\sum_{k=0}^{\infty}V_k(s,\cdot),\qquad
 \|V_k\|_\infty\leq M_{\rm tr}2^{-k}.
\]
Consequently, for
$P_{k_{\max},\tau}(v)=\sum_{k=0}^{k_{\max}} V_k(\tau,\cdot)$,
\begin{equation}\label{eq:local-tree-tail}
 \|\Phi_\tau(v)-P_{k_{\max},\tau}(v)\|_\infty\leq M_{\rm tr}2^{-k_{\max}}.
\end{equation}
For any two continuous periodic initial functions $v,w$ with
$\max\{\|v\|_\infty,\|w\|_\infty\}\leq B+1$, we have
\begin{equation}\label{eq:local-lipschitz}
 \|\Phi_\tau(v)-\Phi_\tau(w)\|_\infty
 \leq e^{L\tau}\|v-w\|_\infty
 \leq2\|v-w\|_\infty.
\end{equation}
\end{lemma}

\begin{proof}
Set
\[
 G_i(s,x)=v_i(x-c_is),\qquad
 (\mathcal J_i H)(s,x)=\int_0^s H(r,x-c_i(s-r))\,dr.
\]
For a complex parameter $\lambda$, consider the following equation
in the Banach space of continuous periodic vector functions on
$[0,\tau]\times\T$:
\begin{equation}\label{eq:lambda-fixed-point}
 Z=G+\lambda\mathcal JF(Z).
\end{equation}
For every $|\lambda|\leq2$, the right-hand side maps the closed
ball of radius $M_{\rm tr}$ into itself, since
$B+1+2hA_F<M_{\rm tr}$. Its contraction constant is at most
$2hL<1/4$, uniformly in $\lambda$. Starting the Picard iteration at
$G$, every iterate is holomorphic in $\lambda$, and the convergence
is uniform on the closed disc $|\lambda|\leq2$. The limit is therefore
holomorphic for $|\lambda|<2$ and has norm at most $M_{\rm tr}$.
Write its Taylor expansion as
$Z=\sum_{k\geq0}\lambda^kV_k$. Applying Cauchy's coefficient estimate
on a circle of radius $r<2$ and then letting $r\uparrow2$ yields
$\|V_k\|_\infty\leq M_{\rm tr}2^{-k}$. At $\lambda=1$, the fixed
point is the required continuous solution. Summing the bounds for
$k>k_{\max}$ proves \eqref{eq:local-tree-tail}.

For initial functions $v,w$, subtract their characteristic integral
equations. Both solutions stay in the same polydisc, where $F$ has
Lipschitz constant at most $L$. Gronwall's inequality gives the first
inequality in \eqref{eq:local-lipschitz}; the second follows from
$Lh<1/8<\log2$.

The coefficients also have an explicit recurrence. Comparing powers
of $\lambda$ in \eqref{eq:lambda-fixed-point}, we obtain
$V_{0,i}=G_i$ and, for $k\geq1$,
\begin{equation}\label{eq:coefficient-recurrence-v2}
 V_{k,i}=
 \sum_{\alpha\in\mathcal A_i}a_{i,\alpha}\mathcal J_i
 \left(
 \sum_{k_1+\cdots+k_{|\alpha|}=k-1}
       \prod_{\ell=1}^{|\alpha|}V_{k_\ell,j_\ell}
 \right).
\end{equation}
For $|\alpha|=0$, the inner sum is $1$ when $k=1$ and $0$
otherwise. Thus a constant monomial contributes exactly once, at
order one. For a linear monomial, the inner sum has the single
term with $k_1=k-1$.
\end{proof}

For example, for the scalar equation $z_t+cz_x=z^2$ with initial
function $v$, the first three coefficients are
\[
 V_0(s,x)=v(x-cs),\qquad
 V_1(s,x)=s\,v(x-cs)^2,\qquad
 V_2(s,x)=s^2v(x-cs)^3.
\]
At order two, the recurrence contains both products $V_0V_1$ and
$V_1V_0$. Their characteristic integrals each equal
$s^2v(x-cs)^3/2$. Although the values agree, both occurrences are
needed. The ordered-tree encoding below preserves precisely this
distinction between the two positions in the monomial $z^2$.

For an observation time $t\in[0,T]$, divide $[0,t]$ into $J$
equal intervals of length $\tau=t/J\leq h$. Starting with the exact
initial function, apply the same truncated expansion on each interval:
\begin{equation}\label{eq:restarted-profiles-v2}
 w_0=z^0,\qquad w_{j+1}=P_{k_{\max},\tau}(w_j),\qquad 0\leq j<J.
\end{equation}
Set $E_j=\|w_j-z(j\tau,\cdot)\|_\infty$. Whenever $E_j\leq1$,
we have $\|w_j\|_\infty\leq B+1$, so the lemma applies.
Comparing one approximate step with one exact step gives
\[
 E_{j+1}\leq2E_j+M_{\rm tr}2^{-k_{\max}},\qquad
 E_j\leq(2^j-1)M_{\rm tr}2^{-k_{\max}}.
\]
In particular, the choice
\begin{equation}\label{eq:N-counting}
 k_{\max}=n+J+\lceil\log_2M_{\rm tr}\rceil+6
\end{equation}
makes the displayed bound smaller than one at every step. Induction
therefore justifies all $J$ applications of the lemma and gives
$E_J\leq2^{-n-6}$. The number $J$ is fixed, while the common length
$\tau=t/J$ varies continuously with $t$; no decision about which
fixed interval contains the observation time is required.

\subsection{Encoding the expanded terms by ordered trees}\label{subsect:3.2}

We next represent the terms in the finite expression for $w_{J,i}(x)$.
Distinct occurrences are kept distinct even when their values agree.
In particular, the encoding must retain the multiplicities introduced
when products of sums are expanded in
Eq.~\eqref{eq:coefficient-recurrence-v2}.

A \emph{local tree of component $i$} is an ordered rooted tree
representing one term on a single time interval. It is either a data
leaf of component $i$, representing $G_i$, or a \emph{reaction vertex}
labelled $(i,\alpha)$, representing one use of the monomial
$a_{i,\alpha}w^\alpha$ under $\mathcal J_i$. Such a vertex has exactly
$|\alpha|$ ordered children, of components
$j_1,\ldots,j_{|\alpha|}$. Here ``reaction vertex'' includes constant
monomials, with no children, and linear monomials, with one child.
The number of these vertices is the \emph{reaction count}; a constant
monomial contributes one to this count.

Induction on $k$ in \eqref{eq:coefficient-recurrence-v2} shows that
$V_{k,i}$ is the sum over precisely the local trees of reaction count
$k$. A tree with reaction vertices $v$ has
$\sum_v|\alpha(v)|$ edges, so it has at most $1+dk$ vertices.
Subtracting its $k$ reaction vertices shows that at most
$1+(d-1)k$ of its vertices are data leaves.
This explains our choice of the truncation parameter.
Indeed, for $d\geq2$, a $d$-ary tree of depth $k_{\max}$
may have $d^{k_{\max}}$ leaves. On the other hand,
bounding the reaction count by $k_{\max}$ gives a linear
bound on the number of vertices.

The substitutions in Eq.~\eqref{eq:restarted-profiles-v2} are represented
by finite sets $\mathcal E_j^i$, defined recursively. The set
$\mathcal E_0^i$ contains one initial-data leaf of component $i$.
For $j>0$, choose a local tree of component $i$ with reaction count
at most $k_{\max}$. At every data leaf of component $i'$, substitute
an independently chosen element of $\mathcal E_{j-1}^{i'}$.
We record this substitution by replacing the data leaf with a unary
\emph{transition vertex}, whose child is the chosen earlier tree.
Thus a transition vertex marks passage to the preceding time
interval. Reaction vertices retain their labels and ordered children.

We now fix the output component $i$ and encode the expanded
trees in $\mathcal E_J^i$.

\begin{lemma}
\label{lem:tree-codes-v2}
Put
\begin{equation}\label{eq:tree-size-v2}
 R=dk_{\max}+2,\qquad K=2R^J.
\end{equation}
Then every tree in $\mathcal E_J^i$ has at most $K$ vertices. For a fixed
integer $\rho\geq1$ depending only on $F$ and $m$, these trees can be
encoded by binary strings of the same length $\ell=\rho K$.
A deterministic algorithm decides validity in time polynomial in $K$,
and each tree has exactly one valid code.

For each valid code $\sigma$, the evaluation rules below define a
continuous integrand $H_\sigma$ on $[0,1]^K$ such that
\begin{equation}\label{eq:flat-integral-sum}
 w_{J,i}(x)=
 \sum_{\sigma\in\{0,1\}^{\ell}}
       \int_{[0,1]^K}H_\sigma(q;t,x)\,dq.
\end{equation}
For an invalid code, set $H_\sigma=0$. This identity preserves every
coefficient and every multiplicity in the expansion.
\end{lemma}

\begin{proof}
\emph{(1) Vertex bound.}
Let $S_j$ be the largest number of vertices in a tree in any
$\mathcal E_j^i$. Replacing a local data leaf by a transition vertex
leaves the original vertex count unchanged and adds an earlier tree
of size at most $S_{j-1}$. The bounds for local trees therefore give
$S_0=1$ and
\[
 S_j\leq 1+dk_{\max}+\bigl(1+(d-1)k_{\max}\bigr)S_{j-1}.
\]
Consequently $S_j+1\leq R(S_{j-1}+1)$, and induction gives
$S_J\leq2R^J-1<K$.

\smallskip\noindent
\emph{(2) Codes and their validation.}
Use an alphabet consisting of one initial-leaf symbol, one transition-vertex
symbol, one symbol for each pair $(i,\alpha)$, and a padding symbol.
Assign distinct $\rho$-bit words to these finitely many symbols, with
the all-zero word assigned only to padding. Write the vertices in
preorder and append padding to obtain exactly $K$ symbols. Codes
containing unused $\rho$-bit words are invalid.

The parser starts at the root with interval level $J$ and
component $i$. At a node with current pair $(j,i')$, it applies
the following rules. At level zero it accepts only an initial-data
leaf. At a positive level it accepts only a transition vertex or a
reaction vertex. A transition vertex has one child, parsed at
$(j-1,i')$. A reaction symbol $(i',\alpha)$ must have the
prescribed ordered children, all at level $j$, with the
components specified by $\alpha$.
The parser additionally returns the number of
reaction vertices in the current local tree. A transition vertex returns zero,
and a reaction returns one plus the counts returned by its children.
The count within the child of a transition vertex is checked
separately: it belongs to the preceding time interval. Reject a code
if any local count exceeds $k_{\max}$. Once the root subtree has
been parsed, require every remaining symbol to be padding. A stack
implementation reads at most $K$ symbols and uses polynomially many
bits. Because each symbol specifies its number of children, the end
of each subtree is uniquely determined. Together with the fixed
padding convention, this gives one code for each expanded tree.

\smallskip\noindent
\emph{(3) Evaluation of a valid code.}
To evaluate $H_\sigma$, number the reaction vertices in preorder
and assign one coordinate $q_v$ to each reaction vertex $v$.
A recursive evaluation is specified by a level $j$, a component $i$,
a time $s$ within that interval, and a spatial position $y$. The
common interval length $\tau=t/J$ is fixed throughout the evaluation.
Use the following rules.
\begin{enumerate}
 \item An initial leaf returns $z_i^0(y)$.
 \item A transition vertex returns its child's value at level $j-1$, component
       $i$, time $\tau$, and position $y-c_is$.
 \item A reaction vertex $(i,\alpha)$ sets
       $r=sq_v$ and $y'=y-c_i(s-r)$, and returns
       \[
       a_{i,\alpha}s
       \prod_{\ell'=1}^{|\alpha|}
       \bigl[\text{value of child }\ell'
         \text{ at }(j,j_{\ell'},r,y')\bigr].
       \]
\end{enumerate}
Start at $(J,i,\tau,x)$. Unused cube coordinates do not occur in the
integrand. For a reaction with no children, the returned value is
$a_{i,0}s$.

The factor $s$ in the reaction rule is the Jacobian of the change
of variable $r=sq_v$ in the characteristic integral. At a transition
vertex, $y-c_is$ is the foot of the current characteristic at the
start of its interval. The child represents the approximation
$w_{j-1}$ at that position. It must therefore be evaluated at time
$\tau$ in its own interval, even if the current time $s$ is smaller
than $\tau$.

\smallskip\noindent
\emph{(4) Equality of the sum with the restarted expansion.}
For one local tree, induction on the vertices shows that its
integral is the corresponding term of
\eqref{eq:coefficient-recurrence-v2}. Products of child integrals
are written as integrals over independent variables for each child
occurrence, including occurrences with identical subtrees. Fubini's
theorem applies to these bounded continuous integrands on finite
cubes.

Now induct on the interval level $j$. At each data leaf, the sum over
possible earlier trees is exactly the substituted component of
$w_{j-1}$. Expanding these products gives independent choices at
the ordered leaf positions. Thus repeated factors have exactly the
multiplicity prescribed by the algebraic expansion. The number of
reaction vertices in each local tree determines its order $k$, so
summing over the permitted trees is the same as summing over
$0\leq k\leq k_{\max}$. Finally, adding unused coordinates with
integration range $[0,1]$ does not change an integral. These
observations prove \eqref{eq:flat-integral-sum}.
Lemma~\ref{lem:tree-codes-v2} is proved.
\end{proof}

\subsection{Bounds and finite-precision evaluation of one integrand}\label{subsect:3.3}

To obtain a counting algorithm, we need a uniform bound on the
integrands and a deterministic polynomial-time procedure for
evaluating one of them. This procedure will use only rational
arithmetic and the fixed algorithms for the original initial
functions.

\begin{lemma}\label{lem:integrands-v2}
Choose a fixed integer $C\geq2$ that bounds $T$, all $|c_i|$, all
$|a_{i,\alpha}|$, all $\|z_i^0\|_\infty$, and the Lipschitz constants
of their periodic lifts. Let
\begin{equation}\label{eq:integrand-size-v2}
 c_0=\lceil\log_2(C+1)\rceil,\qquad
 S=16c_0(K+1)^2.
\end{equation}
Then for every valid code, every $0\leq t\leq T$, and every spatial
argument in the fixed representative interval, we have
\begin{equation}\label{eq:integrand-bounds}
 |H_\sigma|\leq2^S,\qquad
 \operatorname{Lip}_{q}(H_\sigma)\leq2^S,
\end{equation}
where the cube has the maximum norm. At rational arguments, one can
compute an integer $a$ with
\[
 |H_\sigma(q;t,x)-a2^{-b}|\leq2^{-b}
\]
in time polynomial in $K$, $b$, and the total bit length of the
rational arguments, uniformly in the code $\sigma$.
\end{lemma}

\begin{proof}
During evaluation, every local time is $\tau$ times a product of cube
coordinates, with a return to $\tau$ at transition vertices. Hence $0\leq s\leq T$
and $\operatorname{Lip}_q(s)\leq CK$.
Along a path, a spatial argument is the initial $x$ plus at most $K$
characteristic displacements. Each displacement has Lipschitz
constant at most $2C^2(K+1)$. Thus every spatial argument has
Lipschitz constant at most $4C^2(K+1)^2$.
In fact, its absolute displacement from $x$ is at most
$T\max_i|c_i|$: within one interval the successive nonnegative durations
telescope to at most $\tau$, and there are at most $J$ intervals.
Choose the fixed interval for evaluating the initial periodic
functions to contain all these positions with a margin of at least
one unit at each endpoint. This permits the dyadic rounding below
without leaving the interval. Evaluation of the periodic lift
requires no exact test at a period boundary.

The final integrand is a product of at most $K$ factors: a factor
$a_{i,\alpha}s$ for each reaction vertex and a factor
$z_i^0(y)$ for each initial leaf. Each factor has magnitude at most
$C^2$. A reaction factor has Lipschitz constant at most $C^2K$;
an initial-data factor has Lipschitz constant at most
$4C^3(K+1)^2$. The product inequality therefore gives
\[
 |H_\sigma|\leq C^{2K},\qquad
 \operatorname{Lip}_{q}(H_\sigma)
 \leq4K(K+1)^2C^{2K+1}.
\]
Both quantities are at most $2^S$ for the value in
Eq.~\eqref{eq:integrand-size-v2}.

For the finite-precision algorithm, first compute all local times
and spatial arguments by exact rational arithmetic. Each local time contains at most $K$ input factors, and each
spatial argument is a sum of at most $K$ products of this kind.
The numerator and denominator lengths remain polynomial even if
these expressions are evaluated without cancellation. Next compute
exactly the product $A_\sigma$ of the coefficient and Jacobian
factors $a_{i,\alpha}s$. There are at most $K$ such factors; hence
this rational number also has polynomial bit length, and
$|A_\sigma|\leq C^{2K}$.

For each of the at most $K$ initial-data occurrences, request an
approximation with error $2^{-p}$, where
\begin{equation}\label{eq:integrand-guard-v2}
 p=b+\lceil\log_2(K+1)\rceil+3Kc_0+4.
\end{equation}
To evaluate an initial function at a rational argument, first round
the argument to $p+c_0+2$ fractional bits. Its Lipschitz bound makes
the resulting change in value at most $2^{-p-2}$. Computing the
value at the rounded argument with error at most $2^{-p-2}$ therefore
suffices for the requested error $2^{-p}$. The product of these
dyadic values and $A_\sigma$ is computed by exact rational arithmetic.
Since approximate leaf values have magnitude at most $C+1$, the
telescoping product estimate bounds its error by
\[
 K(C+1)^{3K}2^{-p}\leq2^{-b-4}.
\]
Round the final rational value to the nearest multiple of $2^{-b}$,
using a fixed rule for ties. This adds at most $2^{-b-1}$ and proves
the asserted error bound. There are at most $K$ initial-function
calls, at the polynomial precision \eqref{eq:integrand-guard-v2},
so the total bit cost is polynomial. Invalid codes return zero
without evaluating any data.
\end{proof}

\subsection{Two queries to a single counting function are enough}\label{subsect:3.4}

We first show how to approximate a sum of integrals when the
dimension of the integration domain is polynomially bounded in
the requested precision.

\begin{lemma}
\label{lem:counting-quadrature-v2}
For each precision parameter $n\in \N$, let $\ell,S,D$ be nonnegative integers computable
in polynomial time from $1^n$ and bounded by fixed polynomials
in $n$. For each $\sigma\in\{0,1\}^\ell$ and all admissible rational
arguments $t,x$, suppose that the function
$q\mapsto H_\sigma(q;t,x)$ on $[0,1]^D$ satisfies
\eqref{eq:integrand-bounds}. Assume that a single deterministic
algorithm, given $1^n,\sigma,1^b$ and rational $q,t,x$, returns
an integer $a$ such that
\[
 |H_\sigma(q;t,x)-2^{-b}a|\leq2^{-b}
\]
in time polynomial in $n$, $b$, and the total encoding length of
$q,t,x$. Then
\[
 \sum_{\sigma\in\{0,1\}^{\ell}}
       \int_{[0,1]^D}H_\sigma(q;t,x)\,dq
\]
can be approximated to within $2^{-n-8}$ in time polynomial in
$n$ and the total encoding length of $t,x$, using two nonadaptive
queries to one fixed $\#\mathrm P$ function.
\end{lemma}

\begin{proof}
Choose
\begin{equation}\label{eq:counting-precision-v2}
 q_*=n+\ell+S+12,\qquad b=n+\ell+12.
\end{equation}
Divide each coordinate interval into $2^{q_*}$ equal parts and
use the midpoint rule on the resulting $2^{q_*D}$ subboxes.
The maximum-norm distance from a point of a subbox to its midpoint
is at most $2^{-q_*-1}$. Since the whole cube has volume one, the
Lipschitz bound gives an integration error at most
$2^{S-q_*-1}$ for each integrand. There is no additional factor
$D$ in this estimate because the Lipschitz bound uses the maximum
norm. Summing over the $2^\ell$ codes gives total quadrature error
at most $2^{\ell+S-q_*-1}\leq2^{-n-13}$.

Write $r=(r_1,\ldots,r_D)$, $0\leq r_j<2^{q_*}$, for a grid index.
Its midpoint coordinates are $(2r_j+1)2^{-q_*-1}$ and have total
description length $O(D(q_*+1))$ under the explicit dyadic encoding. Compute, deterministically,
an integer $a_{\sigma,r}$ satisfying
\[
 \left|H_\sigma\bigl((2r+1)2^{-q_*-1};t,x\bigr)
       -a_{\sigma,r}2^{-b}\right|\leq2^{-b}.
\]
The normalized sum of all evaluation errors is at most
$2^{\ell-b}=2^{-n-12}$. Moreover
$|a_{\sigma,r}|\leq2^{b+S+1}$, so it has at most $b+S+3$ signed
bits, and is obtained in polynomial time.

Fix the deterministic evaluator, including its rounding convention.
Write $\xi$ for its discrete input parameters, including $1^n$ and
the rational observation arguments. For $e\in\{0,1\}$, define
\[
 \mathsf{Count}(e,\xi)
    =\sum_{\sigma,r}\max\{(-1)^e a_{\sigma,r},0\}.
\]
The same nondeterministic machine computes this count for either
value of $e$. On input $(e,\xi)$, it guesses $\ell$ bits for
$\sigma$, $Dq_*$ bits for the grid index $r$, and $b+S+3$ bits
for a nonnegative integer $y$. It then runs the deterministic
evaluator to obtain $a_{\sigma,r}$ and accepts precisely when
$y<\max\{(-1)^e a_{\sigma,r},0\}$. For each pair $(\sigma,r)$,
the number of accepting choices of $y$ is the required summand:
the available range of $y$ contains it because
$|a_{\sigma,r}|\leq2^{b+S+1}$.

All guessed strings have polynomial length. The rational midpoint
coordinates also have polynomial total length, since both $D$ and
$q_*$ are polynomially bounded in $n$. Thus the deterministic
verification on each branch takes polynomial time. Malformed input
encodings are rejected; a fixed polynomial clock for the evaluator
makes the machine polynomial-time on every discrete input.
Consequently $\mathsf{Count}$ is one ordinary $\#\mathrm P$
function. Each of its two answers has at most
$\ell+Dq_*+b+S+4$ bits.

The deterministic output
\[
 2^{-b-Dq_*}\bigl(\mathsf{Count}(0,\xi)-\mathsf{Count}(1,\xi)\bigr)
\]
can therefore be formed in deterministic polynomial time. The sum
of the quadrature and evaluation errors is below $2^{-n-8}$.
Both queries $(0,\xi)$ and $(1,\xi)$ are determined before either
answer is read. Their answers are nonnegative integers; subtraction
and multiplication by the displayed dyadic factor are deterministic
operations. Since the evaluator is fixed, the count is
an integer-valued function of finite strings. Different valid
approximations to a real input may lead to different such strings,
which is permitted by the representation of real functions.
\end{proof}

Now we finish the main proof of Section~\ref{sec:transport-v2}.

\begin{proof}[Proof of Theorem~\ref{thm:transport-counting}]
First consider rational $t\in[0,T]$ and rational $x$ in a fixed
rational interval containing the spatial observation interval with
a margin of one unit at each endpoint. Choose $k_{\max}$ as in
Eq.~\eqref{eq:N-counting}. Because $J,d,\rho,C$ are fixed, the integers
$K,\ell,S$ in \eqref{eq:tree-size-v2} and
\eqref{eq:integrand-size-v2} can be computed in polynomial time and
are bounded by fixed polynomials in $n$.
Lemmas~\ref{lem:tree-codes-v2} and \ref{lem:integrands-v2} therefore
allow us to apply Lemma~\ref{lem:counting-quadrature-v2} with $D=K$.
Its output approximates $w_{J,i}(x)$ with error at most $2^{-n-8}$.
The accumulated error of the $J$ truncated expansions is at most
$2^{-n-6}$, so the error relative to $z_i(t,x)$ is smaller than
$2^{-n-5}$. The component index $i$ may be included among the
finite input parameters of the same counting function.

For definiteness, extend this counting function by zero on encodings
with $t\notin[0,T]$, spatial arguments outside the chosen rational
interval, or component indices outside $\{1,\ldots,m\}$. These are
polynomial-time checks on rational inputs. Together with the clock
and malformed-input rejection in the preceding lemma, they specify
a total function on finite strings.

For real observation arguments we first obtain a Lipschitz bound
from the given data. Let $L_0$ be a common Lipschitz bound for
the initial functions and put $c_*=\max_i|c_i|$. Comparing the
characteristic integral equations for $z(t,x+\eta)$ and $z(t,x)$
and applying Gronwall's inequality gives
\[
 \|z(t,\cdot+\eta)-z(t,\cdot)\|_\infty
 \leq L_0 e^{Lt}|\eta|\leq X|\eta|,\qquad X=L_0e^{LT}.
\]
For $0\leq s\leq t\leq T$, integration along a characteristic gives
\[
 |z_i(t,x)-z_i(s,x-c_i(t-s))|\leq A_F(t-s).
\]
Thus $|z_i(t,x)-z_i(s,x)|\leq(A_F+c_*X)(t-s)$.
In the maximum norm on the observation arguments we may therefore
take any integer $L_z\geq\max\{1,A_F+(1+c_*)X\}$ as a Lipschitz
bound for $z$.
 
Read the Cauchy names to precision
$n+\lceil\log_2L_z\rceil+8$. Replace the rational time approximation
by the nearest endpoint of $[0,T]$ if it lies outside this interval;
this is computable because $T$ is rational and does not increase
the error. Keep the spatial approximation unchanged: it lies in
the enlarged rational interval chosen above. Thus no reduction
modulo $2\pi$ or endpoint test is needed.

The change in the solution value is at most $2^{-n-8}$. Apply the
rational algorithm with precision parameter $n+2$, obtaining an
additional error smaller than $2^{-n-7}$. Their sum is below
$2^{-n}$. The rational arguments have polynomial encoding length,
and both inputs to $\mathsf{Count}$ are prepared from them before
the oracle is queried. This proves the real-function assertion.
\end{proof}

\subsection{Application to the defocusing cubic Klein--Gordon equation}\label{subsect:3.5}

\begin{corollary}\label{cor:kg-counting}
Fix a positive rational $T$. Let $f\in C^2(\T)$ and $g\in C^1(\T)$
be fixed polynomial-time computable periodic functions.
Then the classical solution of
\[
 u_{tt}-u_{xx}+u+u^3=0,\qquad
 (u,u_t)|_{t=0}=(f,g)
\]
has $u$, $u_t$, and $u_x$ in $\FP^{\#\mathrm P}$ on
$[0,T]\times\T$.
\end{corollary}

\begin{proof}
First, $f'$ is polynomial-time computable. Fix an integer $M\geq0$
such that $\|f''\|_\infty\leq2^M$, and set $\delta=2^{-n-M}$.
Taylor's theorem gives
\[
 \left|f'(x)-\frac{f(x+\delta)-f(x)}{\delta}\right|
 \leq 2^{M-1}\delta=2^{-n-1}.
\]
Approximating both function values to within $2^{-2n-M-2}$
contributes at most another $2^{-n-1}$ after division by $\delta$.
The periodic lift of $f$ can be evaluated on a fixed enlarged
interval. Since $M$ is fixed, this computation takes polynomial time.

Put $a=u_t+u_x$, $b=u_t-u_x$, and $z=(u,a,b)$. The equivalent
transport system is
\begin{equation}\label{eq:kg-transport-v2}
 u_t=(a+b)/2,\qquad
 a_t-a_x=-u-u^3,\qquad b_t+b_x=-u-u^3,
\end{equation}
with initial data $(f,g+f',g-f')$. The velocities are $0,-1,1$ and
the reactions are polynomial with rational coefficients. These
initial functions are $C^1$, Lipschitz and polynomial-time
computable. Conversely, let $(u,a,b)$ be a $C^1$ solution of
\eqref{eq:kg-transport-v2} with these initial data. Integrating
the first equation in time and differentiating in $x$ gives
\[
 2u_x(t,x)=2f'(x)+\int_0^t (a_x+b_x)(s,x)\,ds.
\]
Subtracting the last two equations gives $(a-b)_t=a_x+b_x$.
Since $(a-b)(0,x)=2f'(x)$, we obtain $a-b=2u_x$.
Thus both $u_t=(a+b)/2$ and $u_x=(a-b)/2$ are $C^1$,
so $u$ is $C^2$ and satisfies the Klein--Gordon equation.

\emph{Regularity and continuation.}
We first explain why the local continuous solutions are classical
for $C^1$ initial functions, and why a bounded solution can be
continued. The argument applies to any fixed polynomial $F$ in
\eqref{eq:transport-general}. Lemma~\ref{lem:local-counting-v2}
provides a continuous solution $z=G+\mathcal JF(z)$ on a short
interval, where $G_i(t,x)=z_i^0(x-c_it)$. On a closed interval
$[0,t]$ of existence, write $\|\cdot\|_{[0,t]}$ for the spacetime
uniform norm. Choose a ball containing the range of $z$, and let
$L_*$ bound the induced matrix norm of $DF$ on that ball.
For $C^1$ initial functions, the linear integral equation
$w=G_x+\mathcal J(DF(z)w)$ has a unique continuous solution,
constructed by Picard iteration on successive short intervals.
To identify it with $z_x$, define
$D_\eta z(s,x)=[z(s,x+\eta)-z(s,x)]/\eta$ for $\eta\ne0$ and put
\[
 A_\eta(s,x)=\int_0^1 DF\bigl(z(s,x)
         +\theta[z(s,x+\eta)-z(s,x)]\bigr)\,d\theta .
\]
Translation commutes with each characteristic integral. Hence
$D_\eta z=D_\eta G+\mathcal J(A_\eta D_\eta z)$.
Subtracting the equation for $w$ and applying Gronwall gives
\[
 \|D_\eta z-w\|_{[0,t]}\leq e^{L_*t}
 \left(\|D_\eta z^0-(z^0)'\|_\infty
   +t\,\|A_\eta-DF(z)\|_{[0,t]}\|w\|_{[0,t]}\right).
\]
The first error tends to zero because $z^0$ is $C^1$, and the
second does so by uniform continuity of $z$ and $DF$ on their
compact ranges. Hence the difference quotients converge uniformly
to $w$, proving that $z_x=w$ is continuous. Differentiation along
the characteristics gives $z_{i,t}=F_i(z)-c_i z_{i,x}$, so $z$ is
classical. The equation for $w$ also yields
$\|z_x(t)\|_\infty\le e^{L_*t}\|(z^0)'\|_\infty$.

For smooth data, put $W_r=\partial_x^r z$. The differentiated
characteristic equation has reaction
\[
 DF(z)W_r+P_r(z,W_1,\ldots,W_{r-1}).
\]
The product rule gives a polynomial $P_r$ at each fixed $r$, with $P_1=0$.
Inductively, the functions $(z,W_1,\ldots,W_{r-1})$ form a
continuous solution of a polynomial transport system. Applying the
same difference-quotient argument to that system constructs $W_r$.
Its displayed equation is linear in $W_r$, with coefficients and
inhomogeneous term determined by the lower derivatives. Gronwall's
inequality therefore bounds $W_r$ on each closed interval on which
those derivatives are bounded. The transport equations then give
the time derivatives. This proves the required regularity at every
fixed finite order.

The length of the local existence interval in
Lemma~\ref{lem:local-counting-v2} depends only on a bound for the
solution and on $F$. Suppose that the solution stays bounded up to
a finite maximal existence time. Starting less than one such interval
before that time produces a continuous extension beyond it. Uniqueness
makes the extension agree with the existing solution, and the
regularity argument makes it classical. This proves continuation
whenever the solution remains bounded.

\smallskip
\emph{Global bound for the cubic equation.}
For the present equation, with $d\mu=dx/(2\pi)$, the energy
\[
 E=\int_{\T}\left(
 \frac{u_t^2+u_x^2+u^2}{2}+\frac{u^4}{4}\right)d\mu
\]
is conserved: multiply the equation by $u_t$ and integrate by parts
using periodicity. If a fixed integer $R\geq1$ bounds
$\|f\|_{C^2}$ and $\|g\|_{C^1}$, then
$E\leq2R^2+R^4$. The one-dimensional Fourier estimate
$\|v\|_\infty\leq2\|v\|_{H^1}$ yields
$\|u(t)\|_\infty\leq2\sqrt{2E}\leq U$, where
$U=10(R+R^2)$ is a convenient rational bound. Integrating the last
two equations in \eqref{eq:kg-transport-v2} along characteristics
gives
\[
 \|a(t)\|_\infty,\ \|b(t)\|_\infty
 \leq2R+T(U+U^3),\qquad 0\leq t\leq T.
\]
These bounds hold on every local existence interval within $[0,T]$;
the preceding continuation argument extends the solution throughout
$[0,T]$. Since $T$ was arbitrary, it is global. All hypotheses of
Theorem~\ref{thm:transport-counting} are now verified. Linear
combinations give the stated bounds for $u_t$ and $u_x$.
In fact, two nonadaptive queries suffice for each of $u_t$ and $u_x$.
Use the same truncation and precision for $a$ and $b$. To approximate
$(a\pm b)/2$, add one bit to the tree code to select the component
and multiply its integrand by $1/2$ for $a$ and by $\pm1/2$ for $b$.
The two families have the same integration dimension and common
bounds, and the average of the two absolute truncation errors is
bounded by the same tolerance. Lemma~\ref{lem:counting-quadrature-v2}
therefore applies once to the combined sum. The choice of output
can be included in the input of the same counting function.
\end{proof}

\begin{remark}
The same method applies to a fixed polynomial semilinear wave
system in one space dimension whenever its reduction to transport
equations satisfies the hypotheses of
Theorem~\ref{thm:transport-counting}. In particular, the
characteristic velocities and the coefficients of the polynomial
right-hand side are rational, and the initial functions of the
reduced system are polynomial-time computable. 
To compute derivatives of a fixed finite order $r$, add
$\partial_xz,\ldots,\partial_x^rz$ as unknowns. The product rule
gives a polynomial system for these functions together with $z$,
with the same constant characteristic velocities. For example,
\[
 (\partial_xz_i)_t+c_i(\partial_xz_i)_x
   =\sum_j(\partial_jF_i)(z)\partial_xz_j.
\]
Repeating this differentiation produces only finitely many equations,
whose number and polynomial degree depend on the fixed order $r$.
If their initial functions are polynomial-time computable and the
original solution together with these derivatives forms a bounded
classical solution, Theorem~\ref{thm:transport-counting} applies to
each added component. This assertion concerns constant characteristic
velocities and classical solutions; it does not assert a corresponding
bound for state-dependent velocities or lower regularity.
\end{remark}


\section{A conditional lower bound for fixed smooth data}
\label{sec:fixed-data-hardness}

Here we construct one fixed smooth initial velocity for which
polynomial-time computation of $x\mapsto u(1/4,x)$ would imply
$\FP=\#\mathrm P$.

The construction uses the counting complexity of integration,
studied by Friedman \cite{Friedman1984} and Ko
\cite[Theorems~5.32--5.33]{Ko1991}. We recall two relevant
results in the formulation of Koswara, Pogudin, Selivanova,
and Ziegler \cite{KPSZ2023}.

By Fact~11(b) of \cite{KPSZ2023}, there exists a polynomial-time
computable smooth function $h_0\colon[0,1]\to[-1,1]$ such that
polynomial-time computation of the real number
\[
 \int_0^1 h_0(y)\,dy
\]
would imply $\mathrm{FP}_1=\#\mathrm P_1$. Here
$\mathrm{FP}_1$ and $\#\mathrm P_1$ denote the unary (tally)
variants of $\FP$ and $\#\mathrm P$, respectively. In this
problem, the only input is the requested precision $1^n$.

For our purposes, we need the corresponding result for
indefinite integration. In this case, the upper endpoint
of integration is an additional input, and the corresponding
complexity classes are $\FP$ and $\#\mathrm P$.

More precisely, by Fact~11(d) and Eq.~(11) of
\cite{KPSZ2023}, there exists a fixed polynomial-time
computable function $h\in C^\infty[0,1]$ such that
\begin{equation}\label{eq:hard-integrand}
 |h|\leq1,\qquad h^{(r)}(0)=h^{(r)}(1)=0\quad(r\geq0),
 \qquad H(a)=\int_0^a h(y)\,dy,
\end{equation}
and polynomial-time computation of $H$ on $[0,1]$ implies
$\FP=\#\mathrm P$. The vanishing derivatives at the endpoints
allow $h$ to be extended smoothly by zero to $\mathbb R$.

As in Remark~12 of \cite{KPSZ2023}, our lower bound is conditional.
To see how the spatial variable encodes the endpoint $a$, first
consider the free wave equation $w_{tt}-w_{xx}=0$ with zero
initial displacement. Take the periodic initial velocity $g_0$
equal to $4h(2y)$ on $0\leq y\leq1/2$ and zero on $1/2<y<2\pi$.
Then d'Alembert's formula gives
\[
 w(1/4,a/2-1/4)
 =\frac12\int_{a/2-1/2}^{a/2}g_0(y)\,dy=H(a)
 \qquad(0\leq a\leq1).
\]
For \eqref{eq:main-kg} we must also control the contribution of
$u+u^3$. We use successively smaller copies of $h$ in a single
initial velocity so that, even after rescaling, this contribution
is small enough to recover $H(a)$
(Lemma~\ref{lem:strip-recovery} and
Theorem~\ref{thm:fixed-data-hardness}).

Before constructing the initial velocity, we recall a standard
consequence of the differentiation criterion of Ko
\cite{Ko1991}.

\begin{lemma}\label{lem:fixed-derivative-ptime}
Let $I$ be a compact interval and let $v$ be smooth and
polynomial-time computable on a neighbourhood of $I$. Then, for
every fixed $r\geq0$, the restriction of $v^{(r)}$ to $I$ is
polynomial-time computable. The same conclusion holds on $\T$
for a smooth polynomial-time computable periodic function. The
algorithm may depend on $r$ and on bounds for higher derivatives.
\end{lemma}
\begin{proof}
Recall that, by \cite[Theorem~6.2(b)]{Ko1991}, the derivative
of a polynomial-time computable $C^1$ function on $[0,1]$
is polynomial-time computable if and only if it has a
polynomial modulus of continuity.

Choose a closed interval $[a,b]$ with rational endpoints $a<b$
containing $I$ and contained in the given neighbourhood. The
rational affine change of variable $x=a+(b-a)y$ transfers the
criterion to $[a,b]$. For each fixed $r\geq1$, boundedness of
$v^{(r+1)}$ there makes $v^{(r)}$ Lipschitz, so it has a linear
modulus. Apply the criterion to $v^{(r-1)}$ and proceed by induction
on $r$. Restricting to $I$ proves the claim. For a periodic function
apply the same argument to its lift on a fixed enlarged interval.
\end{proof}

The next estimate isolates the part of the wave equation used in the
construction. In one space dimension, information propagates at speed
one. If the data vanish to the left of zero, the correction to the free
wave near this edge of the support is integrated over a region of small
width. The lemma gives the required quantitative bound directly.

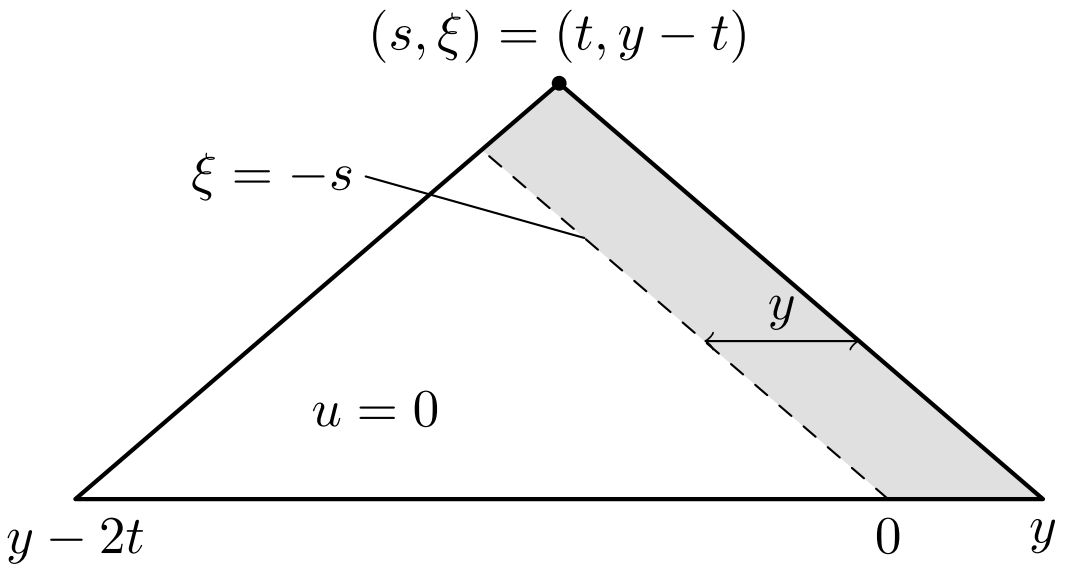
\begin{figure}[htbp]
\centering
\begin{tikzpicture}[x=1.28cm,y=1.10cm,line cap=round,line join=round,
                     every node/.style={font=\small}]
  \fill[black!12] (0,0) -- (.8,0) -- (-1.7,2.5) -- (-2.1,2.1) -- cycle;
  \draw[thick] (-4.2,0) -- (-1.7,2.5) -- (.8,0) -- cycle;
  \draw[dashed] (0,0) -- (-2.1,2.1);
  \draw[<->] (-.95,.95) -- (-.15,.95)
       node[midway,above=1pt,inner sep=1pt] {$y$};
  \node at (-2.65,.54) {$u=0$};
  \draw[thin] (-1.57,1.57) -- (-2.7,1.94)
     node[left,inner sep=2pt] {$\xi=-s$};
  \fill (-1.7,2.5) circle (1.4pt);
  \node[above] at (-1.7,2.5) {$(s,\xi)=(t,y-t)$};
  \node[below] at (-4.2,0) {$y-2t$};
  \node[below] at (0,0) {$0$};
  \node[below] at (.8,0) {$y$};
\end{tikzpicture}
\caption{The backward cone at fixed observation time $t$. The base to
the left of zero carries zero initial data. At each time $s$, the part
that can contribute to the reaction integral (shaded) has width at most
$y$, the distance from zero to the right endpoint of the base.}
\label{fig:support-strip}
\end{figure}

\begin{lemma}
\label{lem:strip-recovery}
Let $Q$ be locally Lipschitz with $Q(0)=0$ and
$|Q(v)|\leq L|v|$ for $|v|\leq1$, where $L\geq1$.
Take $t>0$ and $0<y\leq2t$, and consider the backward cone
\[
 \mathcal K=\{(s,\xi):0\leq s\leq t,\quad
                     y-2t+s\leq\xi\leq y-s\}.
\]
Suppose that $u$ is $C^2$ up to the boundary of $\mathcal K$ and
satisfies $u_{tt}-u_{xx}+Q(u)=0$ there, with zero initial displacement
and initial velocity $g$. Thus all partial derivatives of total order
at most two, including the mixed derivatives, are continuous up to
the boundary, and the equation holds pointwise.
Suppose $g$ vanishes on $[y-2t,0]$ and put
\[
 G=\tfrac12\int_{y-2t}^{y}|g(\xi)|\,d\xi.
\]
If $2G<1$ and $Lty\leq1$, then
\begin{equation}\label{eq:cone-reaction-error}
 \left|u(t,y-t)-\tfrac12\int_{y-2t}^{y}g(\xi)\,d\xi\right|
 \leq LtyG .
\end{equation}
\end{lemma}
\begin{proof}
Put $R=u_t+u_x$ and $S=u_t-u_x$. The wave equation gives
$R_t-R_x=-Q(u)$ and $S_t+S_x=-Q(u)$, with
$R(0,x)=S(0,x)=g(x)$. Integrating these equations along the lines
$x+t=\mathrm{constant}$ and $x-t=\mathrm{constant}$, respectively,
and then using $u_t=(R+S)/2$ and $u(0,x)=0$, gives Duhamel's formula
\begin{equation}\label{eq:hard-duhamel}
 u(s,\xi)=\tfrac12\int_{\xi-s}^{\xi+s}g(v)\,dv
 -\tfrac12\int_0^s\int_{\xi-(s-r)}^{\xi+(s-r)}
                         Q(u(r,v))\,dv\,dr .
\end{equation}
The first term is the solution of the equation with $Q=0$, and will be
called the free-wave term. Its absolute value is at most $G$ at every
point of $\mathcal K$, because $[\xi-s,\xi+s]\subseteq[y-2t,y]$.

We first justify the vanishing of $u$ in the part of the cone reached
only from zero data. Fix $(s,\xi)\in\mathcal K$ with $\xi+s\leq0$.
The base of its backward cone lies in $[y-2t,0]$, so the free-wave term
vanishes everywhere on this smaller cone. Let $\tilde{L}$ be a Lipschitz
constant of $Q$ on a compact interval containing zero and the range of
$u$ there. If $m(r)$ is the supremum of $|u|$ on its section at time
$r$, formula~\eqref{eq:hard-duhamel}, together with $Q(0)=0$, gives
\[
 m(r)\leq \tilde{L}t\int_0^r m(v)\,dv.
\]
Indeed each integration interval has length at most $2t$.
Gronwall's inequality implies $m(r)=0$, and hence $u(s,\xi)=0$.

At time $s$ the right edge of $\mathcal K$ is $\xi=y-s$.
The part where $u$ may be nonzero is therefore contained in
$-s<\xi\leq y-s$, whose width is $y$; see
Figure~\ref{fig:support-strip}. Let $M(s)$ be the supremum of $|u|$
on the full section of $\mathcal K$ at time $s$. As long as $M(r)\leq1$
for $0\leq r\leq s$, the bound $|Q(u)|\leq L|u|$ and the preceding
support estimate give
\[
 M(s)\leq G+\tfrac12Ly\int_0^s M(r)\,dr
       \leq Ge^{Lys/2}\leq Ge^{1/2}<1.
\]
The function $M$ is continuous, and $M(0)=0$ because the initial
displacement is zero. If it first reached one, this same estimate would
give a strict inequality at that time. It follows that the estimate
holds throughout $[0,t]$, and in particular $M(s)\leq2G$.
Finally, the second term in~\eqref{eq:hard-duhamel}, evaluated at
$(t,y-t)$, has absolute value at most
\[
 \tfrac12\int_0^t y\,L(2G)\,dr=LtyG.
\]
This gives~\eqref{eq:cone-reaction-error}.
\end{proof}

Now we construct the desired initial velocity for which
polynomial-time computation of $x\mapsto u(1/4,x)$ would imply
$\FP=\#\mathrm P$.

In the next theorem we use
$\|g\|_{C^k}=\sum_{r=0}^k\|g^{(r)}\|_\infty$.

\begin{theorem}\label{thm:fixed-data-hardness}
There exists a fixed real-valued $g\in C^\infty(\T)$ such that $g$ and
each of its fixed-order derivatives are polynomial-time computable,
and the unique classical solution of
\[
 u_{tt}-u_{xx}+u+u^3=0,\qquad u(0,x)=0,\quad u_t(0,x)=g(x),
\]
has the following property: if $x\mapsto u(1/4,x)$ is polynomial-time
computable on $\T$, then $\FP=\#\mathrm P$. Consequently, polynomial-time
evaluation of $u$ on $[0,1]\times\T$ also implies $\FP=\#\mathrm P$.
Moreover, for every prescribed integer $k\geq0$ and rational $\delta>0$,
there is such a datum with $\|g\|_{C^k}<\delta$. The algorithms and their
bounds may depend on this fixed datum and on the fixed derivative order.
\end{theorem}
\begin{proof}
\emph{Construction and smoothness.}
We put disjoint rescaled copies of $h$ into the initial velocity. Their
widths decrease geometrically, and their amplitudes decrease faster
than every power of their widths. This ensures smoothness where the
supports accumulate, while leaving enough information to recover $H$.
Extend the function in \eqref{eq:hard-integrand} by zero to a smooth
function $\bar h$ on $\mathbb R$. For $j\geq1$, set
\[
 \ell_j=2^{-j},\qquad w_j=2^{-j-3},\qquad \alpha_j=2^{-j^2},
 \qquad I_j=[\ell_j,\ell_j+w_j].
\]
On $[0,2\pi]$ put
\begin{equation}\label{eq:hard-velocity}
 g(x)=\sum_{j\geq1}\alpha_j\bar h((x-\ell_j)/w_j),
\end{equation}
and extend periodically. The intervals $I_j$ are pairwise disjoint,
lie in $(0,1)$, and accumulate only at zero. On $I_j$ the derivative
of order $r$ has absolute value at most
\begin{equation}\label{eq:hard-derivative-bound}
 \|h^{(r)}\|_\infty 2^{-j^2+r(j+3)}.
\end{equation}
The vanishing of all derivatives of $h$ at its endpoints makes these
derivatives agree with zero across each endpoint of $I_j$. To check
smoothness at the accumulation point, extend each piecewise derivative
formula by the value zero at the origin. For every fixed $r\geq0$ we have
\[
 \sup_{x\in I_j}\frac{|g^{(r)}(x)|}{x}
 \leq \|h^{(r)}\|_\infty\,2^{-j^2+r(j+3)+j}
 \xrightarrow[j\to\infty]{}0,
\]
since $x\geq\ell_j=2^{-j}$. In the intervening gaps the quotient
vanishes. Thus the piecewise derivatives extend continuously by zero
at the origin, and the displayed difference quotient gives derivative
zero there at every induction step. The datum also vanishes near
$2\pi$, so its periodic extension is smooth.

\smallskip
\emph{Polynomial-time evaluation.}
For precision $2^{-m}$ retain $m_{\mathrm{cut}}=m+3$ summands. The discarded tail is
bounded, uniformly in $x$, by
\[
 \sum_{j>m_{\mathrm{cut}}}2^{-j^2}\leq\sum_{j>m_{\mathrm{cut}}}2^{-j}=2^{-m_{\mathrm{cut}}}.
\]
Since $h(0)=h(1)=0$, its zero extension satisfies
\[
 \bar h(y)=h(\max(0,\min(1,y))).
\]
The map $y\mapsto\max(0,\min(1,y))$ is polynomial-time computable
and $1$-Lipschitz. This expression evaluates the extension without
having to decide whether a real argument is exactly an endpoint. For $j\leq m_{\mathrm{cut}}$, the affine map
$x\mapsto(x-\ell_j)/w_j$ has coefficients of bit length $O(m_{\mathrm{cut}})$ and
Lipschitz constant $2^{j+3}$. Hence its composition with clipping and
$h$ can be evaluated to $b=m+\lceil\log_2m_{\mathrm{cut}}\rceil+4$ bits using only
polynomially many input bits and operations. Multiply by the exact
dyadic $\alpha_j$, sum the $m_{\mathrm{cut}}$ approximations, and round once. The
sum of the function-evaluation errors is at most $m_{\mathrm{cut}}2^{-b}$; the
truncation and rounding errors leave the total below $2^{-m}$.
The denominators of the retained $\alpha_j$ have $O(m_{\mathrm{cut}}^2)$ bits, so
this is a bit-cost estimate as well as an arithmetic-operation count.
A periodic lift on any fixed bounded interval is also polynomial-time
computable: sum finitely many translates of the compactly supported
zero-extended expression, using polynomial-time approximations to
$2\pi$. Smoothness supplies a fixed Lipschitz bound for the translation
error. Lemma~\ref{lem:fixed-derivative-ptime} now proves the assertion
about every fixed derivative.

\smallskip
\emph{Recovery of the integral at time $1/4$.}
The cubic defocusing solution is global and smooth by the energy and
characteristic continuation argument in Corollary~\ref{cor:kg-counting}
and its differentiated equations. Set $t_*=1/4$ and, for $j\geq2$ and
$0\leq a\leq1$, put
\begin{equation}\label{eq:hard-observation}
 y=\ell_j+w_ja,\qquad x_j(a)=y-t_*,\qquad
 A_j=\alpha_jw_j/2=2^{-j^2-j-4}.
\end{equation}
We work with the periodic lift. The cone base $[y-1/2,y]$ lies in
$[-1/2,1/2]$ and contains zero. Its negative part carries no data.
On its positive part it contains all the intervals $I_k$ for $k>j$,
the segment $[\ell_j,y]$ of $I_j$, and no interval with index $k<j$.
In particular the free-wave term is
\[
 \tfrac12\int_{y-1/2}^y g(v)\,dv
       =A_jH(a)+H(1)\sum_{k>j}A_k .
\]
We only use the bound $|H(1)|\leq1$, so the reduction need not
compute $H(1)$. Since $A_{k+1}/A_k=2^{-2k-2}$ and $|h|\leq1$,
\[
 A_j^{-1}\sum_{k>j} A_k\leq
  \frac{2^{-2j-2}}{1-2^{-2j-2}}\leq2^{-2j-1},
 \qquad G=\tfrac12\int_{y-1/2}^y |g(v)|\,dv\leq 2A_j .
\]
For $Q(v)=v+v^3$, take $L=2$. Then $2G<1$ and $Lt_*y<1$, so
Lemma~\ref{lem:strip-recovery} applies. The region that contributes to the reaction integral has
width at most $y\leq(9/8)2^{-j}$, even though the observation time stays
fixed. After division by $A_j$, the lemma bounds the correction to the
free-wave term by $Lt_*yG/A_j\leq2Lt_*y$.
Adding the contribution of the smaller intervals gives
\begin{equation}\label{eq:hard-recovery}
 \left|A_j^{-1}u(t_*,x_j(a))-H(a)\right|
   \leq 2Lt_*y+2^{-2j-1}
   \leq y+2^{-2j-1}<2^{1-j}.
\end{equation}

\smallskip
\emph{The computation of $H$ from the solution.}
Suppose the fixed spatial profile $u(t_*,\cdot)$ is polynomial-time
computable. To approximate $H(a)$ within $2^{-n}$, with $n\geq1$, choose
\[
 j=n+4,\qquad n_u=n+j^2+j+6 .
\]
Evaluate this profile at $x_j(a)$ to accuracy $2^{-n_u}$ and multiply
by $A_j^{-1}$. The amplified evaluation error is at most
$2^{j^2+j+4-n_u}=2^{-n-2}$. The recovery error in
\eqref{eq:hard-recovery} is below $2^{-n-3}$. Rounding once to $n+2$
fractional bits leaves total error below $2^{-n}$.

To answer a query at precision $s$ for $x_j(a)$, query the name of
$a$ at precision $s+2$, obtaining $\widetilde a$ with
$|a-\widetilde a|\leq2^{-s-2}$. Round
$\ell_j+w_j\widetilde a-t_*$ to the nearest multiple of $2^{-s}$
and return the integer multiplying $2^{-s}$. The error is at most
$w_j2^{-s-2}+2^{-s-1}<2^{-s}$. For representatives in $[0,2\pi]$,
we have $x_j(a)<0$ for $j=n+4$, so we can add an approximation to
$2\pi$ with error at most $2^{-s-2}$ before rounding. The total
error is still below $2^{-s}$. These operations take time polynomial
in $s+j$. Both $n_u$ and the bit length of $A_j^{-1}$ are $O(n^2)$.
Thus the composition computes $H$ in
polynomial time on real inputs. By the choice of $h$ in
\eqref{eq:hard-integrand}, this implies $\FP=\#\mathrm P$.

\smallskip
\emph{Making the prescribed derivatives arbitrarily small.}
For fixed $r$, completing the square in
\eqref{eq:hard-derivative-bound} gives
\[
 \|g^{(r)}\|_\infty
 \leq\|h^{(r)}\|_\infty
             2^{\lceil r^2/4+3r\rceil}.
\]
Fix an integer $G_k$ greater than the sum of these bounds for
$0\leq r\leq k$, and choose a fixed dyadic $\kappa=2^{-b}\leq1$
with $\kappa G_k<\delta$. Replace every $\alpha_j$ by
$\kappa\alpha_j$. The derivative estimates prove the required
smallness. Both $G$ and every $A_j$ acquire the same factor $\kappa$, so the
hypotheses of Lemma~\ref{lem:strip-recovery} still hold and
\eqref{eq:hard-recovery} has the same right-hand side.
Increasing $n_u$ by $b$ compensates for the new rescaling.
For each fixed $k,\delta$ we choose these derivative bounds and
$\kappa$ once. The additional precision $b$ is then constant throughout
the reduction. As in Lemma~\ref{lem:fixed-derivative-ptime}, the choice
of bounds is nonuniform in the smooth function and derivative order.
Theorem~\ref{thm:fixed-data-hardness} is proved.
\end{proof}

Note the following: if $h\not\equiv0$, the velocity $g$ in \eqref{eq:hard-velocity}
fails the bound in \eqref{eq:kg-input-gevrey} for every finite
Gevrey order. Indeed, restricting $g^{(2j)}$ to $I_j$ gives
\[
 \|g^{(2j)}\|_\infty
 \geq 2^{j^2+6j}\|h^{(2j)}\|_\infty
 \geq 2^{j^2+6j}(2j)!\,\|h\|_\infty .
\]
The second inequality follows from Taylor's theorem at zero and
\eqref{eq:hard-integrand}. On the other hand, if
$W_\sigma g\in L^2$ for some $q\geq1$ and $\sigma>0$, then
Cauchy--Schwarz gives, for every $r\geq1$,
\[
 \|g^{(r)}\|_\infty
 \leq \|W_\sigma g\|_2
 \left(\sum_{k\in\mathbb Z}e^{-\sigma |k|^{1/q}}\right)^{1/2}
 \left(\frac{2qr}{e\sigma}\right)^{qr}.
\]
Here we maximized $x^r e^{-(\sigma/2)x^{1/q}}$ over $x\geq0$.
For $r=2j$ the logarithm of this upper bound is $O(j\log(j+1))$,
contradicting the lower bound above. The same argument applies
to any nonzero scalar multiple of $g$.

\section{Consequences and extensions}
\label{sec:extensions}

First, we give a characterization of polynomial-time solvability.

\begin{corollary}\label{cor:collapse}
The following are equivalent.
\begin{enumerate}[label=(\roman*)]
\item $\mathrm{FP}=\#\mathrm P$.
\item For every fixed pair of smooth polynomial-time computable
periodic initial functions, the solution map $(t,x)\mapsto u(t,x)$
of \eqref{eq:main-kg} is polynomial-time computable on $[0,1]\times\T$.
\item For every such pair the spatial profile $x\mapsto u(1/4,x)$ is
polynomial-time computable on $\T$.
\end{enumerate}
In (ii) and (iii), polynomial-time computability of every fixed-order
derivative of the data follows from Lemma~\ref{lem:fixed-derivative-ptime}.
\end{corollary}
\begin{proof}
Assume (i). By Corollary~\ref{cor:kg-counting} with $T=1$, for each
fixed pair in (ii) we can approximate $u(t,x)$ using the two counts
of Theorem~\ref{thm:transport-counting}. Under (i), both counts can
be computed in deterministic polynomial time. This proves (ii).
Setting $t=1/4$ gives (iii). Applying (iii) to the pair $(0,g)$
from Theorem~\ref{thm:fixed-data-hardness} yields (i).
\end{proof}

The equivalence also holds if the pairs in (ii) and (iii) range
over all fixed polynomial-time computable $f\in C^2(\T)$ and
$g\in C^1(\T)$. Indeed, Corollary~\ref{cor:kg-counting} applies
under these hypotheses, and the witness to the converse in
Theorem~\ref{thm:fixed-data-hardness} is smooth.

Next, we consider fixed defocusing odd polynomial equations.

\begin{theorem}
\label{thm:odd-polynomial-extension}
Fix $p\geq1$ and nonnegative rational coefficients $a_1,\ldots,a_p$.
For the real periodic equation
\begin{equation}\label{eq:odd-polynomial-kg}
 u_{tt}-u_{xx}+u+F(u)=0,
 \qquad F(u)=\sum_{j=1}^p a_j u^{2j+1},
\end{equation}
the following statements hold.
\begin{enumerate}[label=(\alph*)]
\item With fixed Gevrey order $q$, the representation of
Definition~\ref{def:enriched-access}, and bound \eqref{eq:kg-input-gevrey},
energy-norm evolution has the same
parameterized polynomial-time conclusion as
Theorem~\ref{thm:kg-gevrey-ptime}. The polynomial may depend on the fixed
coefficients, $p$, and $q$.
\item For fixed polynomial-time computable $f\in C^2(\T)$ and
$g\in C^1(\T)$, the functions $u,u_t,u_x$ belong to
$\FP^{\#\mathrm P}$ on $[0,T]\times\T$ for every fixed rational
$T>0$. The same holds on any fixed bounded time interval.
\item There exists a fixed smooth polynomial-time computable initial
velocity $g$ such that, for zero initial displacement, polynomial-time
computation of $x\mapsto u(1/4,x)$ implies $\FP=\#\mathrm P$.
For every fixed integer $k\geq0$ and rational $\delta>0$, such a
$g$ can be chosen with $\|g\|_{C^k}<\delta$.
\end{enumerate}
\end{theorem}
\begin{proof}
\emph{Energy and quantitative Gevrey control.}
The conserved real energy is
\[
 E(u)=\tfrac12(\|u_t\|_2^2+\|u\|_{H^1}^2)
       +\sum_{j=1}^p\frac{a_j}{2j+2}\|u\|_{2j+2}^{2j+2}.
\]
The nonnegative coefficients make every potential-energy term
nonnegative. In particular the energy controls $\|u\|_{H^1}$ and
$\|u_t\|_2$. The same identity holds for the Fourier
Galerkin equation, with $P_NF(u_N)$ in place of $F(u)$, because $P_N$
is self-adjoint and $u_{N,t}$ lies in its range. Hence the coordinates of each finite-dimensional Galerkin solution
remain bounded. A solution of a polynomial ODE can be continued while
its coordinates remain bounded, so each Galerkin system exists for
all real times.

Put $a=1/q$ and $U=W_\sigma u_N$. For $d_j=2j+1$, the Fourier argument
in \eqref{eq:kg-commutator}, with $d_j$ factors instead of three, gives
\[
 \|U^{d_j}-W_\sigma(u_N^{d_j})\|_2
 \leq d_j\sigma\||D|^aU\|_2\|\widehat U\|_{\ell^1}^{d_j-1}
 \leq (2j+1)2^{2j}\sigma\|U\|_{H^1}^{2j+1}.
\]
Indeed $1-e^{-\sigma\Delta_a}\leq\sigma\Delta_a$, where
$\Delta_a=\sum_{\nu=1}^{d_j}|k_\nu|^a-|\sum_\nu k_\nu|^a\geq0$;
expand the sum bounding $\Delta_a$, put its differentiated factor in
$\ell^2$, and the other factors in $\ell^1$.
The positive modified energy
\[
 \mathcal E_\sigma
 =\tfrac12(\|U_t\|_2^2+\|U\|_{H^1}^2)
       +\sum_{j=1}^p\frac{a_j}{2j+2}\|U\|_{2j+2}^{2j+2}
\]
therefore satisfies
\begin{equation}\label{eq:odd-energy-derivative}
 \mathcal E_\sigma'
 \leq\sigma\sum_{j=1}^p c_j\mathcal E_\sigma^{j+1},
 \qquad c_j=a_j(2j+1)2^{3j+1}.
\end{equation}
These estimates hold uniformly in $N$.
Set the following rational parameters:
\[
 \overline E=1+A^2/2+
       \sum_{j=1}^p\frac{a_j2^{2j}}{2j+2}A^{2j+2},
 \qquad C=1+\sum_{j=1}^p c_j,
\]
\[
 \sigma=\min\left\{\sigma_0,
        \frac{1}{2^{p+2}C\overline E^p(1+T)}\right\},
 \qquad B=2\overline E.
\]
The initial energy is at most $\overline E$: use
$\|U\|_\infty\leq2A$ and $\|U\|_2\leq A$ in each potential term.
While $\mathcal E_\sigma\leq2\overline E$, (\ref{eq:odd-energy-derivative})
gives
\[
 \mathcal E_\sigma'
 \leq C\sigma(2\overline E)^{p+1}
 \leq\frac{\overline E}{2(1+T)}.
\]
Starting from $\mathcal E_\sigma(0)\leq\overline E$, integration gives
$\mathcal E_\sigma(t)\leq\overline E+
 t\overline E/(2(1+T))<2\overline E$ as long as the assumed bound
holds. By continuity it therefore holds for all $0\leq t\leq T$.
Thus the weighted energy norm is bounded by $2\sqrt{\overline E}\leq B$.
Both $B$ and $\sigma^{-1}$ are polynomially bounded in the numerical parameters
of Theorem~\ref{thm:kg-gevrey-ptime}.

\smallskip
\emph{Cutoff and algorithm.}
Suppose that $\|W_\sigma v\|_{H^1}\leq B$ and
$\|W_\sigma w\|_{H^1}\leq B$. Then
\[
 \|F(v)-F(w)\|_2\leq L_B\|v-w\|_2,
 \qquad \|W_\sigma F(v)\|_2\leq R_B,
\]
where
\[
 L_B=\sum_{j=1}^p a_j(2j+1)(2B)^{2j},
 \qquad R_B=\sum_{j=1}^p a_j2^{2j}B^{2j+1}.
\]
The first estimate follows from the difference-of-powers
identity and $\|v\|_\infty,\|w\|_\infty\leq2B$.
The second follows by putting one weighted Fourier factor
in $\ell^2$ and the remaining factors in $\ell^1$.

For integers $M>N\geq1$, the comparison argument leading to
\eqref{eq:kg-cauchy-estimate} gives
\[
 \sup_{0\leq t\leq T}\|(u_M,u_{M,t})-(u_N,u_{N,t})\|_{\mathcal H}
 \leq e^{L_BT}(A+2R_BT)e^{-\sigma N^{1/q}}.
\]
Choose
\[
 N=\max\left\{1,
 \left\lceil\left(
 \frac{n+4+L_BT+A+2R_BT}{\sigma}
 \right)^q\right\rceil\right\}.
\]
This choice of $N$ is polynomially bounded in the stated parameters
and makes the comparison error less than $2^{-n-2}$. Passing to
the limit as in Section~\ref{subsect:2.2} gives a smooth solution.
For uniqueness, consider two mild energy solutions with the same data.
Their displacements $v,w$ are continuous from $[0,T]$ into $H^1$,
so their $H^1$ norms have a common finite bound $K_T$.
The difference-of-powers estimate uses only these unweighted bounds,
so $\|F(v)-F(w)\|_2\leq L_{K_T}\|v-w\|_2$ at each time.
The integral estimate in
Section~\ref{subsect:2.2} and Gronwall's inequality give uniqueness.

In Corollary~\ref{cor:fixed-degree-taylor} we may take
\[
 d=2p+1,\qquad D=4(2N+1),\qquad R=B,\qquad
 K=1+N^2+\sum_{j=1}^p a_j2^{2j}(2N+1)^{2j}.
\]
Indeed, for each output mode of $u_N^{2j+1}$ the first $2j$
frequencies determine the last, and each product contributes at
most $2^{2j}$ terms to each real coordinate. Thus $K$ bounds the
sum of the absolute values of the coefficients of each component. For fixed $p$
the list of monomials can be generated in polynomial time by
enumerating these frequencies, as in the proof of
Corollary~\ref{cor:kg-higher-power}. By \eqref{eq:kg-input-gevrey}
and Lemma~\ref{lem:fourier-access} we can supply the initial Fourier
coordinates. The choice of coordinate precision and the passage to
the energy norm are as in Section~\ref{subsec:assembly-ptime}.
For a real time argument put $Q=(q/\sigma)^q$. The weighted energy
bound gives $\|u_t\|_{H^1}\leq(1+Q)B$, $\|u_{xx}\|_2\leq QB$ and
$\|u\|_2\leq B$. Hence \eqref{eq:odd-polynomial-kg} gives
\[
 \|(u_t,u_{tt})\|_{\mathcal H}
 \leq\|u_t\|_{H^1}+\|u_{xx}\|_2+\|u\|_2+\|F(u)\|_2
 \leq D_T^{(F)}:=2(1+Q)B+R_B.
\]
Query the time name at precision
$n+3+\lceil\log_2(1+D_T^{(F)})\rceil$ and project the returned
approximation onto $[0,T]$. As in \eqref{eq:explicit-time-modulus-v2},
this contributes at most $2^{-n-3}$ to the energy-norm error.
This proves (a).

\smallskip
\emph{The counting-oracle bound and the conditional lower bound.}
For (b), the finite-difference argument at the beginning of the proof
of Corollary~\ref{cor:kg-counting} shows that $f'$ is polynomial-time
computable. Set $a=u_t+u_x$, $b=u_t-u_x$. The transport reaction is
\[
 ((a+b)/2,-u-F(u),-u-F(u)),
\]
a fixed rational polynomial. The conserved energy bounds $\|u\|_\infty$;
integrating the equations for $a,b$ bounds them on each fixed finite
interval. On the resulting state ball the Jacobian of the displayed
polynomial is bounded. The regularity and continuation argument in the proof of
Corollary~\ref{cor:kg-counting} applies: local existence intervals have
a common positive length when the state is bounded, and the
difference-quotient estimate preserves the continuous first derivatives.
The $C^1$ transport solution therefore extends across the chosen interval.
Theorem~\ref{thm:transport-counting} gives (b) for every fixed
positive rational horizon. For negative times apply the same argument
with data $(f,-g)$ and reverse the sign of the time derivative.
For each of $u,u_t,u_x$, write $V_+$ and $V_-$ for the resulting
forward and backward values parametrized by nonnegative time, with
the sign correction included. On $[-T,T]$ the desired value is
\[
 V_+(\max\{t,0\},x)+V_-(\max\{-t,0\},x)-V_+(0,x).
\]
Approximating each of the three terms to within $2^{-n-2}$
and combining the resulting dyadics exactly gives an error
of at most $3\cdot2^{-n-2}<2^{-n}$.
The formula above avoids a sign test on a real input. Taking $T$ large
enough and restricting to the given interval proves (b).

For (c), use the same datum \eqref{eq:hard-velocity} and the observations
\eqref{eq:hard-observation}. On $[-1,1]$, the function
$Q(v)=v+F(v)$ satisfies $|Q(v)|\leq L|v|$ with
$L=1+\sum_{k=1}^p a_k$. Choose a fixed integer $s\geq4$ with
$2^s\geq16(1+L)$ and put $j=n+s$. Since $y\leq(9/8)2^{-j}$ and
$t_*=1/4$, we have $Lt_*y\leq1$. Lemma~\ref{lem:strip-recovery} and
the same tail estimate give a normalized recovery error of at most
\[
 2Lt_*y+2^{-2j-1}\leq (1+L)2^{-j}\leq2^{-n-4}.
\]
For the unscaled datum, $n_u=n+j^2+j+6$ gives amplified evaluation
error $2^{-n-2}$ as in the cubic case. Global existence follows
from (b). For the smallness assertion, multiply $g$ by
$\kappa=2^{-b}$ as in Theorem~\ref{thm:fixed-data-hardness}.
The normalized recovery bound is unchanged, and increasing $n_u$
by $b$ compensates for the additional factor $\kappa^{-1}$.
Theorem~\ref{thm:odd-polynomial-extension} is proved.
\end{proof}

\subsection{An explicit local Dirac--Klein--Gordon application}

The Dirac--Klein--Gordon system couples a first-order equation for
a complex vector to a second-order wave equation for a real function.
For the Cauchy problem on $\R$, Bournaveas~\cite{Bournaveas2000}
proved global existence for data in $L^2\times H^1\times L^2$.
Using the $I$-method, Tesfahun~\cite{Tesfahun2009} established
global well-posedness for a range of Sobolev exponents allowing
negative regularity for the initial spinor.
For data analytic in a strip and satisfying suitable Sobolev bounds,
Selberg and Tesfahun~\cite[Theorem~1]{SelbergTesfahun2015}
proved that the radius of spatial analyticity of the solution
satisfies $\sigma(t)\geq c|t|^{-4}$ for all sufficiently large $|t|$.

Here we consider smooth periodic data. We derive an explicit local
existence time and apply Theorem~\ref{thm:transport-counting} to
obtain an $\FP^{\#\mathrm P}$ bound for pointwise evaluation when
the initial data are polynomial-time computable.

Let $M,m\geq0$ be fixed rational numbers and put
\[
 \alpha=\begin{pmatrix}1&0\\0&-1\end{pmatrix},\qquad
 \beta=\begin{pmatrix}0&1\\1&0\end{pmatrix}.
\]
Write $\psi=(\psi_1,\psi_2)^T$ for a complex two-component function
(the spinor) and $\phi$ for a real-valued function. We use the convention
\begin{equation}\label{eq:dkg-convention}
 i(\partial_t+\alpha\partial_x)\psi=(M-\phi)\beta\psi,
 \qquad
 \phi_{tt}-\phi_{xx}+m^2\phi=\psi^*\beta\psi
\end{equation}
on $\T$, where $\psi^*$ is the conjugate transpose of $\psi$.
Thus $\psi^*\beta\psi=2\operatorname{Re}(\overline\psi_1\psi_2)$
is real. The constants $M,m$ are the mass parameters, and the coupling
coefficient is one. Any other fixed rational coupling coefficients
can be handled by changing the bounds below.
A classical solution has continuously differentiable $\psi$ and twice
continuously differentiable $\phi$, and satisfies these equations and
the initial conditions pointwise.

\begin{corollary}\label{cor:local-dkg}
Fix smooth periodic data $\psi(0)=\psi^0$, $\phi(0)=f$,
$\phi_t(0)=g$. Suppose that $f,g$ and the real and imaginary
parts of both components of $\psi^0$ are polynomial-time computable.
A rational upper bound on the sup norms of these spinor components
and of $f,g+f',g-f'$ determines an explicit rational $T_0>0$.
On $[0,T_0]\times\T$ the unique classical solution of
\eqref{eq:dkg-convention} is pointwise computable in
$\FP^{\#\mathrm P}$. The same holds for $\phi_t,\phi_x$ and for
each fixed finite collection of derivatives of $\psi$ and $\phi$.
The initial data, $T_0$, and the derivative orders are fixed in
this complexity assertion.
\end{corollary}
\begin{proof}
Write $\psi_1=p_1+iq_1$, $\psi_2=p_2+iq_2$, and introduce
$a=\phi_t+\phi_x$, $b=\phi_t-\phi_x$.
The state $z=(p_1,q_1,p_2,q_2,\phi,a,b)$ has seven real components.
Taking real and imaginary parts of the first equation in
\eqref{eq:dkg-convention}, and using the second equation for $a,b$, gives
\begin{align*}
 p_{1,t}+p_{1,x}&=(M-\phi)q_2,&
 q_{1,t}+q_{1,x}&=-(M-\phi)p_2,\\
 p_{2,t}-p_{2,x}&=(M-\phi)q_1,&
 q_{2,t}-q_{2,x}&=-(M-\phi)p_1,\\
 \phi_t&=(a+b)/2,\\
 a_t-a_x&=-m^2\phi+2(p_1p_2+q_1q_2),&
 b_t+b_x&=-m^2\phi+2(p_1p_2+q_1q_2).
\end{align*}
This is a semilinear transport system with constant velocities
$1,1,-1,-1,0,-1,1$ and polynomial right-hand side of total degree at
most two. Its initial state is
\[
 z^0=(\operatorname{Re}\psi_1^0,\operatorname{Im}\psi_1^0,
      \operatorname{Re}\psi_2^0,\operatorname{Im}\psi_2^0,
      f,g+f',g-f').
\]
Conversely, for a $C^1$ solution of the transport system,
integrate $\phi_t=(a+b)/2$ in time and differentiate in space.
Since $a_t-b_t=a_x+b_x$ and $(a-b)(0,x)=2f'(x)$, we get
\[
 2\phi_x(t,x)=2f'(x)+\int_0^t(a_x+b_x)(s,x)\,ds
             =a(t,x)-b(t,x).
\]
Both $\phi_t$ and $\phi_x$ are therefore $C^1$, so $\phi\in C^2$.
Substitution in the transport equations gives
\eqref{eq:dkg-convention} with the required initial data.

We next choose an existence interval from a bound on the initial
functions alone. Fix a rational $R\geq1$ with $\|z^0\|_\infty\leq R$,
and put
\[
 S_{\rm D}=2R+1,
 \qquad P_{\rm D}=1+S_{\rm D}+(M+S_{\rm D})S_{\rm D}+m^2S_{\rm D}+4S_{\rm D}^2,
 \qquad L_{\rm D}=1+M+m^2+10S_{\rm D},
\]
\[
 T_0=\frac{1}{4(1+P_{\rm D}+L_{\rm D})}.
\]
On the ball $\|z\|_\infty\leq S_{\rm D}$ in $\mathbb R^7$, the
polynomial right-hand side $F$ has maximum norm at most $P_{\rm D}$
and is Lipschitz with constant at most $L_{\rm D}$. For example, the scalar reaction has derivative row sum at most
$m^2+8S_{\rm D}$, and each spinor row has sum at most $M+2S_{\rm D}$.
For the listed velocities $c_i$, put $G_i(t,x)=z_i^0(x-c_it)$.
As in Section~\ref{sec:transport-v2}, let $\mathcal J$ denote
integration along these characteristics. On the closed ball
$\|z-G\|_\infty\leq1$ in
$C([0,T_0]\times\mathbb T;\mathbb R^7)$, one has $\|z\|_\infty\leq R+1<S_{\rm D}$.
Every image under $z\mapsto G+\mathcal JF(z)$ is within
$T_0P_{\rm D}<1/4$ of $G$, and the map has contraction factor
$T_0L_{\rm D}<1/4$.
The contraction mapping theorem gives a continuous solution with
norm at most $R+1$. Uniqueness among continuous solutions follows by
applying Gronwall's inequality to their integral equations on any
common compact interval.

Apply the difference-quotient estimate in the proof of
Corollary~\ref{cor:kg-counting} with $t=T_0$ and $L_*=L_{\rm D}$.
This proves that the fixed point has a continuous spatial derivative,
with bound
$e^{L_{\rm D}T_0}\|(z^0)'\|_\infty$, where $z^0$ is the seven-component
initial state. For each $r\geq2$, the polynomial $P_r$ in that proof
is bounded on the range of the lower derivatives by induction.
The linear equation for $W_r$ therefore gives
\[
 \|W_r\|_{[0,T_0]}\le e^{L_{\rm D}T_0}
 \bigl(\|\partial_x^r z^0\|_\infty+T_0\|P_r\|_{[0,T_0]}\bigr).
\]
This holds for every fixed $r$ on the same interval. The transport
equations give all mixed time and space derivatives, so the unique
continuous solution is smooth there.

Lemma~\ref{lem:fixed-derivative-ptime} supplies polynomial-time algorithms
for the initial functions and their spatial derivatives of each fixed order.
Theorem~\ref{thm:transport-counting} therefore applies to the seven-component
system. The identities $\phi_t=(a+b)/2$ and $\phi_x=(a-b)/2$ give the
same bound for these two derivatives.

For the remaining assertion, fix $r$ at least as large as the total
order of every requested derivative. Adjoin \emph{all} spatial derivatives
$\partial_xz,\ldots,\partial_x^rz$. Repeated use of the product rule
gives a finite semilinear transport system for these variables together
with $z$; including the lower derivatives makes the system closed.
Its initial functions are polynomial-time computable, and its solution
is bounded on $[0,T_0]\times\T$ by the preceding estimates.
Theorem~\ref{thm:transport-counting} applies to this enlarged system.
Finally, put $C=\operatorname{diag}(c_1,\ldots,c_7)$. Repeated use of
$z_t=F(z)-Cz_x$ expresses every mixed derivative of total order at most
$r$ as a fixed polynomial in $z,\partial_xz,\ldots,\partial_x^rz$.
Evaluating these polynomials preserves the $\mathrm{FP}^{\#\mathrm P}$
bound, and proves the assertion for every fixed collection of derivatives.
\end{proof}

\appendix
\section{Appendix: Precision estimates for the Gevrey algorithm}
\label{app:precision}

\subsection{Dyadic sampling and rounding in the Fourier transform}
\label{app:fourier-rounding}

Use the notation of Lemma~\ref{lem:fourier-access}. For the
sampling grid in \eqref{eq:fourier-grid-choice}, put
\[
 H_0=A(1+C_s)\sigma_0^{-s},\qquad
 D_0=A(2s)^s(1+2^sC_s)\sigma_0^{-2s}.
\]
The Fourier series and \eqref{eq:explicit-gevrey-tail} give
$\|h\|_\infty\leq H_0$. For the derivative bound, write
\[
 |k|e^{-\sigma_0|k|^{1/s}}
 =\bigl(|k|e^{-(\sigma_0/2)|k|^{1/s}}\bigr)
   e^{-(\sigma_0/2)|k|^{1/s}}.
\]
The first factor is at most $(2s/\sigma_0)^s$. Summing the second
with \eqref{eq:explicit-gevrey-tail} at $\sigma_0/2$ gives
$\|h'\|_\infty\leq D_0$. Choose working precision
\[
 v=m+10+\left\lceil\log_2\bigl((1+H_0)(1+D_0)\bigr)\right\rceil.
\]
For each $j$, approximate $2\pi j/J_{\rm F}$ by a multiple of
$2^{-v}$ with error at most $2^{-v}$, and query $h$ at that
dyadic point with precision $v$.
The argument lies in $[-1,8]$, where the periodic lift is available.
The derivative bound shows that the error caused by moving the sample
point is at most $D_0 2^{-v}$; including the oracle error gives
$(1+D_0)2^{-v}$.

For $|k|\leq N$ and $0\leq j<J_{\rm F}$, compute the least nonnegative residue
$b=(kj)\bmod J_{\rm F}$ by exact integer arithmetic. Then
$e^{-2\pi i kj/J_{\rm F}}=e^{-2\pi i b/J_{\rm F}}$ and $0\leq2\pi b/J_{\rm F}<2\pi$.
The required integer multiplication and division with remainder use
$O(\log(N+1)+\log J_{\rm F})$ bits. Both $j/J_{\rm F}$ and
$b/J_{\rm F}$ are exact rationals in $[0,1)$. Polynomial-time algorithms
for $\pi$, sine, and cosine on bounded intervals therefore compute each
sample point and each real and imaginary component of the exponential
to error $2^{-v}$, using only a constant number of extra precision bits.
Use multiples of $2^{-v}$ for both components. The error in the
product of a sample value and its complex exponential is then at most
$4(1+H_0)(1+D_0)2^{-v}\leq2^{-m-8}$.

Sum these dyadic products exactly and divide the sum by $J_{\rm F}$.
Averaging does not increase the preceding error bound. Rounding each
real and imaginary component to the nearest multiple of $2^{-m-4}$
adds at most $\sqrt2\,2^{-m-5}$ in complex absolute value.
Together with the aliasing error $2^{-m-4}$, this gives total error
less than $2^{-m}$.
All product components can be written with common denominator $2^{2v}$.
Summing $J_{\rm F}$ terms requires at most
$\lceil\log_2 J_{\rm F}\rceil$ additional numerator bits, so these exact
operations also have polynomial bit-cost.

\subsection{Integer lengths in a rational Taylor step}
\label{app:taylor-bit-lengths}

We bound the integer operands in the recurrence
\eqref{eq:taylor-recurrence-v2} and in the subsequent Horner evaluation.
The absolute values of all intermediate products and partial sums are
at most
\[
 M_*=1+H_{\rm T}+C_N(m+2)^2H_{\rm T}^3(4F)^{m+1}.
\]
For the recurrence, apply
$\|a_j\|_\infty\leq H_{\rm T}\rho^{-j}$ to every factor and then
use the bounds on the number of summands and on their coefficients.
In Horner evaluation, each partial polynomial is bounded by
$2H_{\rm T}\rho^{-m}\leq M_*$. Put $D=2^P$.
If $\delta=\alpha/\beta$ is in lowest terms, the denominator divisibility
argument in Lemma~\ref{lem:rational-taylor} shows that every reduced
denominator in the complete calculation divides
$D^{2m+3}(m+1)!\beta^m$.
Combining the magnitude and denominator bounds shows that all reduced
numerators and denominators have binary length at most a constant
multiple of
\begin{equation}\label{eq:taylor-integer-budget}
 \begin{split}
 \Lambda={}&(2m+3)P+(m+1)\lceil\log_2(m+2)\rceil
       +m\operatorname{bits}(\beta)\\
 &+\lceil\log_2(M_*+1)\rceil+4,
 \end{split}
\end{equation}
where $\operatorname{bits}(\beta)$ denotes the binary length of $\beta$.
If each rational is stored in lowest terms, one addition or
multiplication forms integers whose lengths exceed this bound by at
most a constant factor. Reduction by the Euclidean algorithm takes
polynomial time in those lengths. The displayed expression for $M_*$
also shows that $\log_2(M_*+1)$ is polynomial in
$m,\log(N+1),\log(B+3)$.
Combining these bit-length bounds with the operation count in
Lemma~\ref{lem:rational-taylor} proves the asserted bit-cost bound.

\section*{Declarations}

\subsection*{Funding}
The work was funded by the Science Committee of the Ministry of Science and Higher Education of the Republic of Kazakhstan (Grant No.~AP32727201). The work was also supported by Nazarbayev University Faculty Development Competitive Research Grants 201223FD8823. Bazhenov was supported by Nanyang Technological University Start-Up Grant.

\subsection*{Author contributions}
All authors whose names appear on the submission made substantial contributions to the conception and design of the study; drafted the work or revised it critically for important intellectual content; and approved the version to be submitted.

\subsection*{Competing interests}
The authors declare no competing interests.

\subsection*{Declaration of generative AI use}
The authors conceived the research program and developed the overall proof strategies. ChatGPT-6.2 assisted in elaborating the technical details of the proofs, verifying intermediate arguments and references, and preparing the manuscript in LaTeX. After using ChatGPT-6.2, the authors reviewed and edited the content as needed and take full responsibility for the content of the published article.

\bibliographystyle{alpha}
\bibliography{references}

@misc{BBK2023,
  author = {Bacho, A. and Boche, H. and Kutyniok, G.},
  title = {Complexity blowup for solutions of the {Laplace} and the diffusion equation},
  howpublished = {arXiv preprint arXiv:2212.00693v4},
  year = {2023},
  eprint = {2212.00693v4},
  archivePrefix = {arXiv}
}

@misc{BSZ2026,
  author = {Bacho, Aras and Selivanova, Svetlana and Ziegler, Martin},
  title = {Complexity theory for integrable functions},
  year = {2026},
  eprint = {2601.17078v2},
  archivePrefix = {arXiv},
  howpublished = {arXiv preprint arXiv:2601.17078v2}
}

@inproceedings{BGP2012,
  author = {Bournez, Olivier and Gra{\c{c}}a, Daniel S. and Pouly, Amaury},
  title = {On the complexity of solving initial value problems},
  booktitle = {Proceedings of the 37th International Symposium on Symbolic and Algebraic Computation},
  series = {ISSAC '12},
  publisher = {Association for Computing Machinery},
  address = {New York},
  year = {2012},
  pages = {115--121},
  doi = {10.1145/2442829.2442849}
}

@incollection{FWBK2026,
  author = {Fono, Adalbert and Wedlich, Noah and Boche, Holger and Kutyniok, Gitta},
  title = {Complexity theory meets ordinary differential equations},
  booktitle = {Numerical Analysis and Scientific Computing: An Anthology},
  editor = {Koren, Barry and Roose, Dirk},
  series = {Lecture Notes in Computational Science and Engineering},
  volume = {156},
  publisher = {Springer},
  address = {Cham},
  year = {2026},
  pages = {87--113},
  doi = {10.1007/978-3-032-33428-2_4},
  eprint = {2604.09790v1},
  archivePrefix = {arXiv}
}

@article{Friedman1984,
  author = {Friedman, Harvey},
  title = {The computational complexity of maximization and integration},
  journal = {Advances in Mathematics},
  volume = {53},
  number = {1},
  year = {1984},
  pages = {80--98},
  doi = {10.1016/0001-8708(84)90019-7}
}

@article{Kawamura2010,
  author = {Kawamura, A.},
  title = {{Lipschitz} continuous ordinary differential equations are polynomial-space complete},
  journal = {Computational Complexity},
  volume = {19},
  number = {2},
  pages = {305--332},
  year = {2010},
  doi = {10.1007/s00037-010-0286-0}
}

@article{KMRZ2015,
  author = {Kawamura, A. and M{\"u}ller, N. and R{\"o}snick, C. and Ziegler, M.},
  title = {Computational benefit of smoothness: Parameterized bit-complexity of numerical operators on analytic functions and {Gevrey}'s hierarchy},
  journal = {Journal of Complexity},
  volume = {31},
  number = {5},
  pages = {689--714},
  year = {2015},
  doi = {10.1016/j.jco.2015.05.001}
}

@article{KORZ2014,
  author = {Kawamura, A. and Ota, H. and R{\"o}snick, C. and Ziegler, M.},
  title = {Computational complexity of smooth differential equations},
  journal = {Logical Methods in Computer Science},
  volume = {10},
  number = {1},
  pages = {6},
  year = {2014},
  doi = {10.2168/LMCS-10(1:6)2014}
}

@book{Ko1991,
  author = {Ko, K.-I.},
  title = {Complexity Theory of Real Functions},
  series = {Progress in Theoretical Computer Science},
  publisher = {Birkh{\"a}user},
  address = {Boston},
  year = {1991},
  doi = {10.1007/978-1-4684-6802-1}
}

@article{Ko1992,
  author = {Ko, K.-I.},
  title = {On the computational complexity of integral equations},
  journal = {Annals of Pure and Applied Logic},
  volume = {58},
  year = {1992},
  pages = {201--228},
  doi = {10.1016/0168-0072(92)90028-X}
}

@article{KPSZ2023,
  author = {Koswara, I. and Pogudin, G. and Selivanova, S. and Ziegler, M.},
  title = {Bit-complexity of classical solutions of linear evolutionary systems of partial differential equations},
  journal = {Journal of Complexity},
  volume = {76},
  year = {2023},
  pages = {101727},
  doi = {10.1016/j.jco.2022.101727}
}

@article{KoYu2007,
  author = {Ko, Ker-I and Yu, Fuxiang},
  title = {On the complexity of computing the logarithm and square root functions on a complex domain},
  journal = {Journal of Complexity},
  volume = {23},
  number = {1},
  year = {2007},
  pages = {2--24},
  doi = {10.1016/j.jco.2006.05.007}
}

@article{Panizzi2012,
  author = {Panizzi, Stefano},
  title = {On the domain of analyticity of solutions to semilinear {Klein--Gordon} equations},
  journal = {Nonlinear Analysis: Theory, Methods \& Applications},
  volume = {75},
  year = {2012},
  pages = {2841--2850},
  doi = {10.1016/j.na.2011.11.031}
}

@article{PoulyGraca2016,
  author = {Pouly, A. and Gra{\c c}a, D. S.},
  title = {Computational complexity of solving polynomial differential equations over unbounded domains},
  journal = {Theoretical Computer Science},
  volume = {626},
  year = {2016},
  pages = {67--82},
  doi = {10.1016/j.tcs.2016.02.002}
}

@article{PourElRichards1981,
  author = {Pour-El, M. B. and Richards, J. I.},
  title = {The wave equation with computable initial data such that its unique solution is not computable},
  journal = {Advances in Mathematics},
  volume = {39},
  year = {1981},
  pages = {215--239},
  doi = {10.1016/0001-8708(81)90001-3}
}

@book{PourElRichards1989,
  author    = {Pour-El, M. B. and Richards, J. I.},
  title     = {Computability in Analysis and Physics},
  series    = {Perspectives in Mathematical Logic},
  publisher = {Springer-Verlag},
  address   = {Berlin},
  year      = {1989},
  doi       = {10.1007/978-3-662-21717-7}
}

@article{SS2021,
  author = {Selivanova, S. and Selivanov, V. L.},
  title = {Bit complexity of computing solutions for symmetric hyperbolic systems of {PDEs} with guaranteed precision},
  journal = {Computability},
  volume = {10},
  number = {2},
  year = {2021},
  pages = {123--140},
  doi = {10.3233/COM-180215}
}

@inproceedings{SSTZ2021,
  author = {Selivanova, S. and Steinberg, F. and Thies, H. and Ziegler, M.},
  title = {Exact real computation of solution operators for linear analytic systems of partial differential equations},
  booktitle = {Computer Algebra in Scientific Computing},
  series = {Lecture Notes in Computer Science},
  volume = {12865},
  publisher = {Springer},
  year = {2021},
  pages = {370--390},
  doi = {10.1007/978-3-030-85165-1_21}
}

@book{Weihrauch2000,
  author = {Weihrauch, K.},
  title = {Computable Analysis},
  publisher = {Springer},
  address = {Berlin},
  year = {2000}
}

@article{WeihrauchZhong2002,
  author = {Weihrauch, K. and Zhong, N.},
  title = {Is wave propagation computable or can wave computers beat the {Turing} machine?},
  journal = {Proceedings of the London Mathematical Society},
  volume = {85},
  number = {2},
  year = {2002},
  pages = {312--332},
  doi = {10.1112/S0024611502013643}
}

@article{BakhtinMueller2010,
  author = {Bakhtin, Yuri and Mueller, Carl},
  title = {Solutions of semilinear wave equation via stochastic cascades},
  journal = {Communications on Stochastic Analysis},
  volume = {4},
  number = {3},
  year = {2010},
  pages = {425--431},
  doi = {10.31390/cosa.4.3.07}
}

@article{HenryLabordereTouzi2021,
  author = {Henry-Labord{\`e}re, Pierre and Touzi, Nizar},
  title = {Branching diffusion representation for nonlinear {Cauchy} problems and {Monte Carlo} approximation},
  journal = {The Annals of Applied Probability},
  volume = {31},
  number = {5},
  year = {2021},
  pages = {2350--2375},
  doi = {10.1214/20-AAP1649}
}

@article{GuoTiti2013,
  author = {Guo, Yanqiu and Titi, Edriss S.},
  title = {Persistency of analyticity for nonlinear wave equations: An energy-like approach},
  journal = {Bulletin of the Institute of Mathematics, Academia Sinica (New Series)},
  volume = {8},
  number = {4},
  year = {2013},
  pages = {445--479},
  eprint = {1301.0137},
  archivePrefix = {arXiv}
}

@article{daSilvaCastro2021,
  author = {da Silva, Daniel Oliveira and Castro, Alejandro J.},
  title = {Global well-posedness for the nonlinear wave equation in analytic {Gevrey} spaces},
  journal = {Journal of Differential Equations},
  volume = {275},
  year = {2021},
  pages = {234--249},
  doi = {10.1016/j.jde.2020.11.038},
  eprint = {1909.11998},
  archivePrefix = {arXiv}
}

@article{Valiant1979Permanent,
  author = {Valiant, L. G.},
  title = {The complexity of computing the permanent},
  journal = {Theoretical Computer Science},
  volume = {8},
  number = {2},
  year = {1979},
  pages = {189--201},
  doi = {10.1016/0304-3975(79)90044-6}
}

@misc{ChanPrivault2026,
  author = {Chan, Joshua J. Y. and Privault, Nicolas},
  title = {Probabilistic representation and classical solutions of wave equations with complex polynomial nonlinearities},
  howpublished = {arXiv preprint arXiv:2606.18919},
  year = {2026},
  eprint = {2606.18919},
  archivePrefix = {arXiv}
}

@article{LuJiang2008,
  author = {Lu, Dianchen and Jiang, Donghai},
  title = {Computing {Klein--Gordon} equation on {Turing} machine},
  journal = {International Journal of Nonlinear Science},
  volume = {5},
  number = {1},
  year = {2008},
  pages = {39--42}
}

@article{Bournaveas2000,
  author = {Bournaveas, N.},
  title = {A new proof of global existence for the {Dirac} {Klein--Gordon} equations in one space dimension},
  journal = {Journal of Functional Analysis},
  volume = {173},
  number = {1},
  year = {2000},
  pages = {203--213},
  doi = {10.1006/jfan.1999.3559}
}

@article{Tesfahun2009,
  author = {Tesfahun, Achenef},
  title = {Global well-posedness of the {1D} {Dirac--Klein--Gordon} system in {Sobolev} spaces of negative index},
  journal = {Journal of Hyperbolic Differential Equations},
  volume = {6},
  number = {3},
  year = {2009},
  pages = {631--661},
  doi = {10.1142/S0219891609001952}
}

@article{SelbergTesfahun2015,
  author = {Selberg, Sigmund and Tesfahun, Achenef},
  title = {On the radius of spatial analyticity for the {1d} {Dirac--Klein--Gordon} equations},
  journal = {Journal of Differential Equations},
  volume = {259},
  number = {9},
  year = {2015},
  pages = {4732--4744},
  doi = {10.1016/j.jde.2015.06.007}
}

\bigskip

\noindent
(N.~Bazhenov) 
Nanyang Technological University, 21 Nanyang Link, 637371, Singapore; 
nikolay.bazhenov@ntu.edu.sg

\medskip

\noindent
(M.~Mustafa)
School of Computing and Artificial Intelligence (SCAI), Nazarbayev University, 53 Qabanbaybatyr Avenue, Astana, 010000, Kazakhstan; 
manat.mustafa@nu.edu.kz

\medskip

\noindent
(A.~Tesfahun)
School of Computing and Artificial Intelligence (SCAI), Nazarbayev University, 53 Qabanbaybatyr Avenue, Astana, 010000, Kazakhstan; 
achenef.tesfahun@nu.edu.kz

\end{document}